\documentclass{article}
\usepackage{amsmath, amssymb, amsthm}
\usepackage{float}
\usepackage{graphicx}
\usepackage{subcaption}
\usepackage{bm}
\usepackage{enumerate}
\usepackage{comment}
\usepackage{tikz}

\usepackage[pagewise]{lineno}

\usepackage[sortcites=true, sorting=none, backend=biber, style=numeric, doi=true, giveninits=true]{biblatex}
\AtEveryBibitem{
  \clearfield{number}
}

\newtheorem{theorem}{Theorem}[section]
\newtheorem{corollary}[theorem]{Corollary}
\newtheorem{proposition}[theorem]{Proposition}
\newtheorem{lemma}[theorem]{Lemma}
\newtheorem{remark}[theorem]{Remark}

\newtheorem{assumption}[theorem]{Assumption}
\newtheorem{example}[theorem]{Example}

\title{BV spaces with boundary-degenerate anisotropic Finsler weights}

\author{Ole L{\o}seth Elvetun\thanks{Faculty of Science and Technology, Norwegian University of Life Sciences, P.O. Box 5003, NO-1432 {\AA}s, Norway. Email: ole.elvetun@nmbu.no.} }

\begin{document}

\maketitle
\begin{abstract}
We study weighted spaces of bounded variation defined by Finsler integrands that degenerate at the boundary. This class includes weights built from Green's functions of elliptic PDEs, which compensate for depth bias in total variation regularization of inverse source problems. For such weights, coercivity in directions tangential to the boundary is lost, so the resulting space is in general strictly larger than $BV(\Omega)$ and the classical results do not apply. Assuming that coercivity in the normal direction is retained near the boundary, we prove the existence of an $L^1(\partial\Omega)$ trace, a compact embedding into $L^1(\Omega)$, a Meyers--Serrin theorem with Reshetnyak continuity, and a decomposition of the variation of the extension by zero into the interior variation and a weighted boundary term. As a
consequence, standard lower semicontinuity arguments yield existence of minimizers for inverse problems regularized by such weighted Finsler total variations.
\end{abstract}

\section{Introduction}

The space of functions of bounded variation on a domain $\Omega\subset\mathbb R^n$, and its associated total variation semi-norm, is widely used in many settings, and in particular in imaging and inverse problems \cite{RudinOsherFatemi1992,AcarVogel1994,ChambolleLions1997,BurgerOsher2013,Scherzer2009}. The classical total variation is defined by duality: for $u\in L^1(\Omega)$,
\begin{equation*}
  TV(u):=\sup\left\{\int_\Omega u\,\operatorname{div}\varphi\,dx:\
    \varphi\in C^1_c(\Omega;\mathbb R^n),\ |\varphi(x)|\le1\right\},
\end{equation*}
and
\begin{equation*}
  BV(\Omega)=\{u\in L^1(\Omega):TV(u)<\infty\},
\end{equation*}
equipped with the norm $\|\cdot\|_{BV(\Omega)}=\|\cdot\|_{L^1(\Omega)}+TV(\cdot)$.
There is a rich literature on this space, and results concerning completeness, density, embeddings and traces have paved the way for the analysis of problems posed in it \cite{Giusti,AFP,EvansGariepy2015}.

One of the most important uses of this functional is as a regularizer for ill-posed problems. Consider a linear and bounded operator
\begin{equation*}
  F:L^1(\Omega)\rightarrow Y,
\end{equation*}
for some Hilbert space $Y$. For measured data
\begin{equation*}
  g=g^\dagger+e,
\end{equation*}
where $g^\dagger$ is the exact data and $e$ is the aggregated noise (in terms of measurement noise and modeling errors), we frame the minimization problem
\begin{equation*}
  \min_{u\in BV(\Omega)}\frac12\|Fu-g\|_Y^2+\alpha\,TV(u).
\end{equation*}

This formulation --- and its generalization to more general TV functionals \cite{BrediesKunischPock2010,BrediesHoller2020,EsedogluOsher2004,HintermullerRautenberg2017} --- has seen great success in many applications, whereas others
require a modification: the forward operator $F$ can make some regions of
$\Omega$, or some directions of variation, less visible in the data, and this
must be compensated for if one wants to recover information there. The
natural way of doing so is to build the spatial prior into the regularizer.
The most general form of this, which covers scalar weights as well as
coordinate-wise and matrix anisotropies, is the \emph{Finsler total variation} \cite{AmarBellettini1994,Moll2005,GrasmairLenzen2010}
\begin{equation}\label{eq:intro-finsler}
\begin{split}
  TV_\Phi(u)&:=\sup\left\{\int_\Omega u\,\operatorname{div}\varphi\,dx:\
    \varphi\in C^1_c(\Omega;\mathbb R^n),\ \Phi^\circ(x,\varphi(x))\le1\right\}\\
  &\;=\int_\Omega\Phi\Bigl(x,\frac{dDu}{d|Du|}\Bigr)\,d|Du| ,
\end{split}
\end{equation}
where $\Phi(x,\cdot)$ is a convex, even, positively one-homogeneous integrand and $\Phi^\circ(x,q):=\sup\{p\cdot q:\Phi(x,p)\le1\}$ is its polar function\footnote{These definitions will be made more rigorous in the forthcoming sections.}. The choices $\Phi(x,p)=|p|$, $\Phi(x,p)=w(x)|p|$ and $\Phi(x,p)=\sum_iw_i(x)|p_i|$ give the classical, the weighted isotropic and the weighted coordinate-anisotropic total variation, respectively.

If $\Phi$ is uniformly elliptic, i.e.\ $c|p|\le\Phi(x,p)\le C|p|$ with
$0<c\le C<\infty$, then $c\,TV(u)\le TV_\Phi(u)\le C\,TV(u)$, the space
\begin{equation*}
  BV_\Phi(\Omega)=\{u\in L^1(\Omega):TV_\Phi(u)<\infty\}
\end{equation*}
coincides with $BV(\Omega)$ with equivalent norms, and the topological properties of $BV(\Omega)$ carry over. In particular the regularized problems may still be posed over $BV(\Omega)$, and existence of minimizers is guaranteed through the standard combination of lower semicontinuity, coercivity and compact embeddings.

On the other hand --- as will be seen in the next section --- the compensating weights produced by the forward operator typically degenerate towards $\partial\Omega$: $\Phi(x,\cdot)$ remains nondegenerate for $x\in\Omega$, but the lower bound $c$ deteriorates as $x\to\partial\Omega$. Then $BV_\Phi(\Omega)$ is in general strictly larger than $BV(\Omega)$ (Example~\ref{ex:BVneqBVP}), and none of the standard results for $BV(\Omega)$ is readily available. This paper analyses precisely this scenario.

Several authors have previously studied BV spaces with weights that are not bounded away from zero. Baldi \cite{Baldi2001} introduced weighted BV spaces for a subclass of Muckenhoupt $A_1$ weights and proved Poincar\'e and isoperimetric inequalities there, and this theory was recently revisited and extended, partly to merely lower semicontinuous weights, in \cite{Bortz2025}. Athavale, Jerrard, Novaga and Orlandi \cite{AthavaleJerrardNovagaOrlandi2017} studied total variation minimization with weights that are positive in $\Omega$ but may vanish on parts of $\partial\Omega$, motivated by models of Bose--Einstein condensation, and proved existence of minimizers in a weighted $L^2$ space without developing a trace theory. Finsler total variations with discontinuous dependence on $x$ were treated by Amar and Bellettini \cite{AmarBellettini1994}, but under two-sided linear bounds, so that $BV_\Phi(\Omega)=BV(\Omega)$. 

Degenerate anisotropic total variations arise in sub-Riemannian analysis. For
vector fields $X=(X_1,\dots,X_m)$ with coefficient matrix $C(x)$, the $X$-variation is the Finsler total variation with $\Phi(x,p)=|C(x)p|$, which degenerates wherever $C(x)$ loses rank. Isoperimetric and Sobolev inequalities
\cite{GarofaloNhieu1996}, Meyers--Serrin type approximation \cite{FranchiSerapioniSerraCassano1996}, integral representation \cite{MaionePinamontiSerraCassano2020} and traces on non-characteristic surfaces
and intrinsic Lipschitz domains \cite{MontiMorbidelli2002,Vittone2012} are available there. Our transversal nondegeneracy condition is a uniform non-characteristic condition, and for $\Phi=|C(x)p|$ the boundary weight $\Phi(z,\nu(z))=|C(z)\nu(z)|$ is the density of the $X$-perimeter. That theory, however, relies on structured vector fields and the associated Carnot--Carath\'eodory geometry, whereas our integrands are merely continuous, nondegenerate in the interior and degenerate only at the boundary. The weights of \cite{BurgerElvetunNielsen2025,ElvetunNielsen2026} are of this latter type,
and the analysis of the corresponding BV space---traces, compact embeddings and
existence of minimizers---was explicitly left open in \cite{BurgerElvetunNielsen2025}.

The central observation is that degeneracy at the boundary is harmless for
the existence of boundary values as long as it is \emph{anisotropic} in a
suitable sense. Boundary values are determined by the behaviour of $u$ along the normal segments entering $\Omega$, so it suffices that $\Phi$ control the variation in the normal direction near the boundary,
\begin{equation*}
  \Phi(x,p)\ge c\,|p\cdot\nabla d(x)|,
  \qquad d(x):=\operatorname{dist}(x,\partial\Omega),
\end{equation*}
while coercivity in all tangential directions is allowed to deteriorate completely as the boundary is approached. Under this condition, and for $C^{1,1}$ boundaries, we show that $BV_\Phi(\Omega)$ has an $L^1(\partial\Omega)$ trace with the same properties as in $BV(\Omega)$ and that $BV_\Phi(\Omega)$ is compactly embedded in $L^1(\Omega)$, allowing us to guarantee existence of minimizers.

Note that a scalar weight that vanishes at a boundary point degenerates in every direction there and is excluded, whereas a genuinely anisotropic integrand, such as a coordinate-anisotropic integrand whose weights vanish on $\partial\Omega$ only for coordinate directions tangential to the boundary, is not.

The paper is organized as follows. Section~2 explains how degenerate Finsler weights arise naturally in inverse source problems. Section~3 introduces $TV_\Phi$ and $BV_\Phi(\Omega)$, shows that the latter is a Banach space, and proves the integral representation~\eqref{eq:intro-finsler}. Under the transversal nondegeneracy condition mentioned above, Section~4 establishes the trace theorem and the compact embedding into $L^1(\Omega)$. Section~5 proves a Meyers--Serrin theorem and Reshetnyak continuity along the resulting smooth approximations. Section~6 introduces an extended functional $\overline{TV}_\Phi$ and shows that it equals $TV_\Phi$ plus a boundary term with weight $\Phi(z,\nu(z))$ under a mild factorization assumption on $\Phi$. Finally, Section~7 applies the theory to prove existence of minimizers for the variational problems that motivated it.

\section{Background and motivation}\label{sec:motivation}

In many inverse problems the forward operator $F$ attenuates sources unevenly. Sources far from the measurement sensors typically produce much weaker data than sources close to them. Unless this \emph{depth bias} is compensated for, reconstructions will favor shallow sources, and deep sources might be missed.

For sparsity regularization, where $u$ is a Radon measure, spatial compensation is easily achieved. The atoms are Dirac measures, and weighting each atom by its strength under the forward image, $w(x) = \|F\delta_x\|_Y$, gives the regularizer $\int_\Omega w(x)\,d|u|(x)$.

However, for total variation, there is not such a simple relationship between the atoms and the weights. In \cite{BurgerElvetunNielsen2025} and \cite{ElvetunNielsen2026}, weights for TV regularization were instead constructed from Green's functions, extending the idea of Dirac weights for which some exact recovery results were established combined with promising numerical results. 

For $x \in \Omega$, let $G(x,\cdot)$ be the Green's function of the Dirichlet Laplacian
\begin{align*}
    -\Delta_y G(x,\cdot) &= \delta_x \ \ \textnormal{in } \Omega,\\
    G(x,\cdot) &= 0 \ \ \ \textnormal{on }\partial\Omega.
\end{align*}
Integration by parts gives, formally (for smooth $\partial\Omega$ with outward unit normal $\nu$),
\begin{equation*}
  u(x)=\int_\Omega\nabla_yG(x,y)\cdot dDu(y)
      -\int_{\partial\Omega}\partial_{\nu_y}G(x,y)\,\operatorname{Tr}u(y)\,
       d\mathcal H^{n-1}(y).
\end{equation*}

Let $A(y)p:=F[\nabla_y G(\cdot,y)\cdot p]$, which represent the contribution to the data associated with variation at $y$ in the direction $p$. Applying $F$ in the $x$-variable and writing $Du = \tau_u|Du|$, we obtain
\begin{equation*}
  Fu=\int_\Omega A(y)\tau_u(y)\,d|Du|(y)
     -\int_{\partial\Omega}A(y)\nu(y)\,\operatorname{Tr}u(y)\,
      d\mathcal H^{n-1}(y).
\end{equation*}
In analogy to the Dirac weights, this suggests weighting the variation at $y$ in direction $p$ by the strength of the data it generates,
\begin{equation*}
    \Phi(y,p) := \|A(y)p\|_Y.
\end{equation*}
Since $A(y)$ is linear, $\Phi(y,\cdot)$ is a semi-norm, and it is a norm, i.e. $\Phi(y,p) > 0$ for $p \neq 0$, exactly when the $n$ functions $F[\partial_{y_i}G(\cdot,y)]$ are linearly independent. We also note that by the triangle inequality, $\Phi$ is bounded by the coordinate-anisotropic integrand
\begin{equation*}
    \sum_i w_i(y)|p_i|, \quad w_i(y) = \|A(y)e_i\|_Y.
\end{equation*}

The challenge, however, is that $\Phi$ necessarily degenerates at the boundary. Indeed, since $G(x,\cdot)$ vanishes on $\partial\Omega$, so do its tangential derivatives, and $\nabla_yG(x,z)=\partial_{\nu_y}G(x,z)\,\nu(z)$ for $z\in\partial\Omega$.
Hence, formally,
\begin{equation*}
  \Phi(z,p)=|p\cdot\nu(z)|\,\bigl\|F[\partial_{\nu_y}G(\cdot,z)]\bigr\|_Y ,
  \qquad z\in\partial\Omega .
\end{equation*}
This immediately implies that $\Phi(z,\cdot)$ vanishes in all tangential directions, meaning that no uniform positive lower bound $\Phi\ge c|p|$ can exist. However, as long as $F$ does not annihilate the Poisson kernel $\partial_{\nu_y}G(\cdot,z)$, $\Phi(z,\cdot)$ remains bounded below in the normal direction. Assuming that this bound persists near $\partial\Omega$, that is, there are $c,h>0$ such that
\begin{equation*}
  \Phi(x,p)\ge c\,|p\cdot\nabla d(x)| \qquad\text{whenever }0<d(x)<h,
\end{equation*}
where $d:=\operatorname{dist}(\cdot,\partial\Omega)$ and $\nabla d(x)=-\nu$ at the boundary point nearest to $x$, we get precisely the transversal nondegeneracy condition of Assumption~\ref{ass:T}. The coordinate weights behave in the same way.
Formally, $w_i(z)=|\nu_i(z)|\,\|F[\partial_{\nu_y}G(\cdot,z)]\|_Y$, so that $\sum_iw_i(z)|p_i|\ge\|F[\partial_{\nu_y}G(\cdot,z)]\|_Y\,|p\cdot\nu(z)|$. We end the motivation with the remark that this discussion was done in a formal manner to explain the precise shape of the weights and to build a motivation for why the forthcoming analysis is relevant. For a more rigorous discussion of the derivation of the weights and their continuity properties, we refer to \cite{BurgerElvetunNielsen2025}.

\section{Degenerate Finsler total variation}

\subsection{Definition and examples}\label{subsec:finsler-setting}

Throughout, $\Omega\subset\mathbb R^n$ is a bounded, connected open set and $\Phi:\overline\Omega\times\mathbb R^n\to[0,\infty)$ satisfies the following.

\begin{assumption}[Finsler integrand]\label{ass:finsler}
$\Phi$ is continuous, for every $x\in\overline\Omega$ the map
$p\mapsto\Phi(x,p)$ is convex and satisfies $\Phi(x,tp)=|t|\,\Phi(x,p)$ for all $t\in\mathbb R$, $p\in\mathbb R^n$, and $\Phi$ is nondegenerate in the interior:
\begin{equation}\label{eq:interior-pos}
  \Phi(x,p)>0\qquad\text{for all }x\in\Omega,\ p\ne0 .
\end{equation}
\end{assumption}

We write $S^{n-1}:=\{p\in\mathbb R^n:|p|=1\}$ for the unit sphere and denote by $\eta_\Phi$ the modulus of continuity of $\Phi$ in the $x$-variable, 
\begin{equation*}
    \eta_\Phi(t) := \sup\bigl\{|\Phi(x,p)-\Phi(y,p)|:x,y \in \overline\Omega, |x-y| \leq t, p \in S^{n-1}\bigr\}.
\end{equation*}

By continuity and 1-homogeneity of $\Phi$ and compactness of $\overline\Omega$ there exists a constant $\Lambda_\Phi < \infty$ and, for every compact $K \subset \Omega$, a constant $c_K := \min_{K \times S^{n-1}}\Phi > 0$ such that
\begin{equation}\label{eq:Phi-bounds}
  \Phi(x,p)\le \Lambda_\Phi|p|\quad(x\in\overline\Omega),
  \qquad
  \Phi(x,p)\ge c_K|p|\quad(x\in K).
\end{equation}
Note that the upper bound is uniform up to the boundary whereas the lower bound may deteriorate as $K$ approaches $\partial\Omega$, and $\Phi(z,\cdot)$ may vanish on a nontrivial subspace at points $z\in\partial\Omega$. 

Since $\Phi(x,\cdot)$ is 1-homogeneous and convex, it is sublinear and consequently also Lipschitz: 
\begin{equation*}
    |\Phi(x,p)-\Phi(x,p')|\le\Phi(x,p-p')\le \Lambda_\Phi|p-p'|.
\end{equation*}

To give the rigorous dual definition of the Finsler TV semi-norm we must first define the set of linear functionals dominated by $\Phi(x,\cdot)$. To this end, for $x\in\overline\Omega$ let
\begin{equation}\label{eq:polar-set}
  B^\circ_\Phi(x):=\bigl\{q\in\mathbb R^n:\ p\cdot q\le\Phi(x,p)\ \text{for all }p\in\mathbb R^n\bigr\}.
\end{equation}
Note that for each fixed $p$, the condition $p \cdot q \leq \Phi(x,p)$ defines a closed half-space, and being the intersection of all these closed and convex half-spaces, $B^\circ_\Phi(x)$ is closed and convex. Due to the 1-homogeneity, we also have
\begin{equation*}
    p \cdot (-q) = (-p)\cdot q \leq \Phi(x, -p) = \Phi(x,p),
\end{equation*}
showing that $B^\circ_\Phi(x)$ is centrally symmetric. Finally, if we take $q \neq 0$ and test with $p = q/|q|$, the inequality gives
\begin{equation*}
    |q| = p \cdot q \leq \Phi(x,p) \leq \Lambda_\Phi|p| = \Lambda_\Phi,
\end{equation*}
showing that $B^\circ_\Phi(x) \subset \overline{B_{\Lambda_\Phi}(0)}$, and therefore also compact. We can therefore invoke Hahn-Banach to assert that $\Phi(x,\cdot)$ is the support function of this set:
\begin{equation}\label{eq:support}
  \Phi(x,p)=\max_{q\in B^\circ_\Phi(x)}p\cdot q .
\end{equation}
Equivalently, $B^\circ_\Phi(x)=\{q\in\mathbb R^n:\Phi^\circ(x,q)\le1\}$ is the closed unit ball of the \emph{polar function}
\begin{equation}\label{eq:polar-fn}
  \Phi^\circ(x,q):=\sup\bigl\{p\cdot q:\ \Phi(x,p)\le1\bigr\}\in[0,\infty].
\end{equation}
By definition and homogeneity,
\begin{equation}\label{eq:gen-CS}
  p\cdot q\le\Phi(x,p)\,\Phi^\circ(x,q)\qquad\text{for all }p,q\in\mathbb R^n
  \text{ with }\Phi^\circ(x,q)<\infty .
\end{equation}
Inside $\Omega$, $\Phi^\circ$ is finite by \eqref{eq:interior-pos}. Where
$\Phi(x,\cdot)$ vanishes on a nontrivial subspace, which may happen at
$x\in\partial\Omega$, $\Phi^\circ(x,q)=+\infty$ unless $q$ is orthogonal to that subspace, and the ball $B^\circ_\Phi(x)$ is lower-dimensional. In particular, $\Phi^\circ$ is not continuous up to $\partial\Omega$, and no bound $\Phi^\circ(x,q)\le C|q|$ holds there. For $u\in L^1(\Omega)$ we can now define the Finsler total variation
\begin{equation}\label{def:TVPhi}
  TV_\Phi(u):=\sup\Bigl\{\int_\Omega u\,\operatorname{div}\varphi\,dx:\
    \varphi\in C_c^1(\Omega;\mathbb R^n),\ \Phi^\circ(x,\varphi(x))\le1\
    \text{for all }x\in\Omega\Bigr\},
\end{equation}
and
\begin{equation}\label{def:BVPhi}
  BV_\Phi(\Omega):=\{u\in L^1(\Omega):TV_\Phi(u)<\infty\},
  \qquad
  \|u\|_{BV_\Phi(\Omega)}:=\|u\|_{L^1(\Omega)}+TV_\Phi(u).
\end{equation}
Fields $\varphi$ as in \eqref{def:TVPhi} are called \emph{admissible}.

\begin{example}\label{ex:Phi}
\leavevmode
\begin{enumerate}
\item[(a)] \emph{Isotropic.} $\Phi(x,p)=|p|$: $\Phi^\circ(x,q)=|q|$,
  $B^\circ_\Phi(x)=\overline{B_1(0)}$ and $TV_\Phi=TV$.
\item[(b)] \emph{Scalar weight.} $\Phi(x,p)=w(x)|p|$ with
  $w\in C(\overline\Omega;[0,\infty))$, $w>0$ in $\Omega$:
  $\Phi^\circ(x,q)=|q|/w(x)$ and $B^\circ_\Phi(x)=w(x)\overline{B_1(0)}$.
\item[(c)] \emph{Coordinate anisotropy.} $\Phi(x,p)=\sum_iw_i(x)|p_i|$ with
  $w_i\in C(\overline\Omega;[0,\infty))$, $w_i>0$ in $\Omega$:
  $\Phi^\circ(x,q)=\max_i|q_i|/w_i(x)$ and
  $B^\circ_\Phi(x)=\prod_i[-w_i(x),w_i(x)]$, so the constraint in \eqref{def:TVPhi}   reads $|\varphi_i|\le w_i$, and the classical anisotropic total variation is the case $w_i\equiv1$.
\item[(d)] \emph{Matrix anisotropy.} $\Phi(x,p)=|A(x)p|$ with
  $A\in C(\overline\Omega;\mathbb R^{n\times n})$ invertible in $\Omega$:
  $B^\circ_\Phi(x)=A(x)^{\mathsf T}\overline{B_1(0)}$, and
  $\Phi^\circ(x,q)=|A(x)^{-\mathsf T}q|$ where $A(x)$ is invertible.
\end{enumerate}
\end{example}

\begin{proposition}[Lower semicontinuity]\label{prop:lsc}
$TV_\Phi$ is lower semicontinuous with respect to the $L^1(\Omega)$-topology.
\end{proposition}

\begin{proof}
For each admissible $\varphi$ the map $u\mapsto\int_\Omega u\operatorname{div}\varphi\,dx$ is $L^1$-continuous, and $TV_\Phi$ is the supremum of these maps.
\end{proof}

\begin{proposition}[Banach space]\label{prop:banach}
$BV_\Phi(\Omega)$ is a Banach space.
\end{proposition}

\begin{proof}
Since $B^\circ_\Phi(x)$ is centrally symmetric, it is easy to show that $TV_\Phi$ is a semi-norm, which in turn implies that $\|\cdot\|_{BV_\Phi(\Omega)}$ is a norm. 

Let $(u_k)$ be Cauchy in $BV_\Phi(\Omega)$. Then $u_k\to u$ in $L^1(\Omega)$, and given $\varepsilon>0$ there is $N$ with $TV_\Phi(u_k-u_l)<\varepsilon$ for $k,l\ge N$. By Proposition~\ref{prop:lsc}, 
\begin{equation*}
    TV_\Phi(u-u_l)\le\liminf_kTV_\Phi(u_k-u_l)\le\varepsilon
\end{equation*}
for $l\ge N$, so $u\in BV_\Phi(\Omega)$ and $u_l\to u$ in $BV_\Phi(\Omega)$.
\end{proof}

\subsection{Integral representation}

\begin{proposition}[Local regularity and representation]\label{prop:rep}
$BV_\Phi(\Omega)\subset BV_{\rm loc}(\Omega)$, and for every open
$U\Subset\Omega$
\begin{equation}\label{eq:Phi-localBV}
  |Du|(U)\le\frac{TV_\Phi(u)}{c_{\overline U}}
  \qquad\text{for all }u\in BV_\Phi(\Omega).
\end{equation}
Moreover, for every $u\in L^1(\Omega)\cap BV_{\rm loc}(\Omega)$, writing
$Du=\tau_u|Du|$ with $|\tau_u|=1$ $|Du|$-a.e.,
\begin{equation}\label{eq:Phi-representation}
  TV_\Phi(u)=\int_\Omega\Phi(x,\tau_u)\,d|Du| ,
\end{equation}
both sides possibly being infinite. In particular $BV(\Omega)\subset BV_\Phi(\Omega)$ with $TV_\Phi\le \Lambda_\Phi\,TV$.
\end{proposition}

\begin{proof}
\emph{Step 1: local finiteness.} By \eqref{eq:Phi-bounds}, if $|q|\le c_{\overline U}$ and $x\in\overline U$ then $p\cdot q\le c_{\overline U}|p|\le\Phi(x,p)$, so $\overline{B_{c_{\overline U}}(0)}\subset B^\circ_\Phi(x)$. Hence for $\psi\in C^1_c(U;\mathbb R^n)$ with $|\psi|\le1$ the field $c_{\overline U}\psi$ is admissible, and $c_{\overline U}\int_\Omega u\operatorname{div}\psi\,dx\le TV_\Phi(u)$. Taking the supremum over $\psi$ gives \eqref{eq:Phi-localBV}.

\emph{Step 2: ``$\le$'' in \eqref{eq:Phi-representation}.} Let $\varphi$ be
admissible, i.e.\ $\Phi^\circ(x,\varphi(x))\le1$. Then \eqref{eq:gen-CS} with
$p=-\tau_u$ and evenness of $\Phi(x,\cdot)$ give
\begin{equation*}
  \int_\Omega u\operatorname{div}\varphi\,dx
  =-\int_\Omega\varphi\cdot\tau_u\,d|Du|
  \le\int_\Omega\Phi(x,-\tau_u)\,d|Du|=\int_\Omega\Phi(x,\tau_u)\,d|Du| .
\end{equation*}

\emph{Step 3: ``$\ge$''.} Ideally, we would like to choose $q(x) \in B^\circ_\Phi(x)$ pointwise with $q(x) \cdot (-\tau_u(x)) = \Phi(x,\tau_u(x))$. Then $-\int q \cdot \tau_u \, d|Du| = \int \Phi(x,\tau_u) \, d|Du|$  exactly, and we would be done. However, this field is not $C^1_c$ and thus not admissible. Thus, we will approximate this discontinuous field by smooth admissible ones. 

To this end, fix an open $U\Subset\Omega$ and $\varepsilon\in(0,1)$,
and put $\xi:=-\tau_u$ and $c:=c_{\overline U}$. Since $\Phi$ is uniformly continuous on the compact set $\overline\Omega \times S^{n-1}$, its modulus of continuity in $x$ satisfies $\eta_\Phi(t) \to 0$ as $t \downarrow 0$. Taken together with the Lipschitz bound in $p$ this gives, for $|p|=1$, 
\begin{equation}\label{eq:Phi-modulus}
  |\Phi(y,p)-\Phi(x,p')|\le\eta_\Phi(|x-y|)+\Lambda_\Phi|p-p'| .
\end{equation}

Since $|Du|(U)<\infty$, Lusin's theorem gives a compact set $K\subset U$ with
$|Du|(U\setminus K)\le\varepsilon$ such that $\xi|_K$ is uniformly continuous. Choose $r\in(0,\operatorname{dist}(K,\partial U))$ with 
\begin{equation*}
    \eta_\Phi(r)\le\varepsilon c \quad \textnormal{and} \quad
    |\xi(x)-\xi(y)|\le\varepsilon \textnormal{ for } x,y\in K, |x-y|<r.
\end{equation*}

Now, if $x,y\in U$, $|x-y|<r$ and $q\in B^\circ_\Phi(y)$, then
$(1-\varepsilon)q\in B^\circ_\Phi(x)$. Indeed, for every $p$,
$\Phi(y,p)\le\Phi(x,p)+\varepsilon c|p|\le(1+\varepsilon)\Phi(x,p)$, so
\begin{equation}\label{eq:move-dual}
  (1-\varepsilon)\,p\cdot q\le(1-\varepsilon)\Phi(y,p)\le(1-\varepsilon)(1+\varepsilon)\Phi(x,p)\le\Phi(x,p).
\end{equation}

Cover $K$ by finitely many balls $B_r(y_k)$ with $y_k\in K$. Since $r < \operatorname{dist}(K,\partial U)$, these balls lie in $U$. By \eqref{eq:support} choose $q_k\in B^\circ_\Phi(y_k)$ with $q_k\cdot \xi(y_k)=\Phi(y_k,\xi(y_k))$, and let $\chi_k\in C^\infty_c(B_r(y_k))$ be nonnegative with $\sum_k\chi_k\le1$ everywhere and $\sum_k\chi_k=1$ on $K$. Put
\begin{equation*}
  \psi:=(1-\varepsilon)\sum_k\chi_k\,q_k\ \in C^\infty_c(U;\mathbb R^n).
\end{equation*}
If $x\in U$ and $\chi_k(x)>0$, then $|x-y_k|<r$, so $(1-\varepsilon)q_k\in B^\circ_\Phi(x)$ by \eqref{eq:move-dual}. Thus $\psi(x)$ is a convex combination of such points and of $0\in B^\circ_\Phi(x)$, where the latter is given the weight $1-\sum_k\chi_k(x)$, so that the linear combination lies in $B^\circ_\Phi(x)$ by convexity. Hence $\psi$ is admissible.

Furthermore, since $|q_k| \leq \Lambda_\Phi$ we get, employing the inequality $|q_k||\xi(x)-\xi(y_k)| \leq \Lambda_\Phi\varepsilon$ and the Lipschitz bound for $\Phi(x,\cdot)$,
\begin{align*}
    q_k\cdot \xi(x)\ge& \, q_k\cdot \xi(y_k)-\Lambda_\Phi\varepsilon \\
    =&\,\Phi(y_k,\xi(y_k))-\Lambda_\Phi\varepsilon \\
    \ge&\,\Phi(x,\xi(y_k))-2\Lambda_\Phi\varepsilon \\
    \ge&\,\Phi(x,\xi(x))-3\Lambda_\Phi\varepsilon.
\end{align*}
Since $\Phi(x,\xi(x))\le\Lambda_\Phi$, this gives
$(1-\varepsilon)\,q_k\cdot \xi(x)\ge\Phi(x, \xi(x))-4\Lambda_\Phi\varepsilon$, and averaging with the weights $\chi_k(x)$, which sum to $1$ on $K$ (and to less than or equal to 1 outside of $K$),
\begin{equation*}
  \psi\cdot \xi\ge\Phi(x,\xi)-4\Lambda_\Phi\varepsilon\quad\text{on }K,
  \qquad
  |\psi\cdot \xi|\le\Lambda_\Phi\quad\text{on }U .
\end{equation*}
Since $\Phi(x,\xi)=\Phi(x,\tau_u)$ by 1-homogeneity and $|Du|(U\setminus K)\le\varepsilon$,
\begin{align*}
  TV_\Phi(u)\ge\int_\Omega u\operatorname{div}\psi\,dx
  &=\int_U\psi\cdot \xi\,d|Du|\\
  &\ge\int_U\Phi(x,\tau_u)\,d|Du|-4\Lambda_\Phi\varepsilon\,|Du|(U)
    -2\Lambda_\Phi\varepsilon .
\end{align*}
Letting $\varepsilon\downarrow0$ gives $TV_\Phi(u)\ge\int_U\Phi(x,\tau_u)\,d|Du|$. Finally let $U\uparrow\Omega$ along an increasing sequence of open sets $U_j\Subset\Omega$, and use monotone convergence.
\end{proof}

In Example~\ref{ex:Phi}(c), \eqref{eq:Phi-representation} reads
$TV_\Phi(u)=\sum_i\int_\Omega w_i\,d|D_iu|$, since $w_i|\tau_{u,i}|\,|Du|=w_i|D_iu|$.
The representation immediately yields control of single directional derivatives wherever $\Phi$ controls the corresponding direction.

\begin{corollary}[Directional control]\label{cor:directional}
Let $U\subset\Omega$ be open, $\zeta:U\to\mathbb R^n$ continuous and $c>0$ with
\begin{equation}\label{eq:dir-hyp}
  \Phi(x,p)\ge c\,|p\cdot\zeta(x)|\qquad\text{for all }x\in U,\ p\in\mathbb R^n .
\end{equation}
Then for every $u\in BV_\Phi(\Omega)$ the measure $D_\zeta u:=\zeta\cdot Du$ on $U$ satisfies $|D_\zeta u|(U)\le TV_\Phi(u)/c$.
\end{corollary}

\begin{proof}
On $U$, $|D_\zeta u|=|\zeta(x)\cdot\tau_u|\,|Du|\le c^{-1}\Phi(x,\tau_u)\,|Du|$. The result follows by integration and the use of \eqref{eq:Phi-representation}.
\end{proof}

\section{Traces and compactness}\label{sec:traces}

\subsection{Transversal nondegeneracy}

Throughout the rest of the paper we write $d(x):=\operatorname{dist}(x,\partial\Omega)$ and $\Sigma_t:=\{x\in\Omega:d(x)<t\}$. Sets such as $\{d\le t\}$ are understood as subsets of $\Omega$, and $L^1$-norms on subsets of $\partial\Omega$ are taken with respect to $\mathcal H^{n-1}$.

As explained in Section~\ref{sec:motivation}, the direction in which $\Phi$ remains nondegenerate near $\partial\Omega$ is the normal direction, which turns with the boundary. We therefore work with boundaries that are regular enough to admit global normal coordinates. The following facts are classical.

\begin{lemma}[Normal coordinates]\label{lem:normal}
Let $\partial\Omega$ be of class $C^{1,1}$, and denote by $\nu$ its outward unit normal. There are $h_\partial>0$ and $C_d>0$ such that the following hold.
\begin{enumerate}
\item[(i)] $\nabla d$ is Lipschitz on $\Sigma_{h_\partial}$ with constant
  $C_d$, $|\nabla d|=1$ there, and $\nabla d$ extends continuously to
  $\partial\Omega$ by $\nabla d=-\nu$. In particular, $\nu$ is Lipschitz, and
  $|\Delta d|\le nC_d$ a.e.\ in $\Sigma_{h_\partial}$.
\item[(ii)] Every $x\in\Sigma_{h_\partial}$ has a unique nearest point
  $\pi(x)\in\partial\Omega$, and $\nabla d(x)=-\nu(\pi(x))$.
\item[(iii)] The map $\Psi(z,s):=z-s\,\nu(z)$ is a bi-Lipschitz bijection from
  $\partial\Omega\times(0,h_\partial)$ onto $\Sigma_{h_\partial}$, with inverse
  $x\mapsto(\pi(x),d(x))$. In particular, $d(\Psi(z,s))=s$, and
  $\Sigma_t=\Psi(\partial\Omega\times(0,t))$ for $0<t\le h_\partial$.
\item[(iv)] The tangential Jacobian $J(\cdot,s)$ of
  $\Psi(\cdot,s):\partial\Omega\to\{d=s\}$ satisfies
  $|J(z,s)-1|\le2nC_ds\le\frac12$, and, for $0<t\le h_\partial$
  and every Borel function $f\ge0$ on $\Sigma_t$,
  \begin{equation}\label{eq:area}
    \int_{\Sigma_t}f\,dx=\int_0^t\!\!\int_{\partial\Omega}
      f\bigl(\Psi(z,s)\bigr)\,J(z,s)\,d\mathcal H^{n-1}(z)\,ds .
  \end{equation}
  The same holds for $f\in L^1(\Sigma_t)$.
\end{enumerate}
\end{lemma}

\begin{proof}
(i)--(iii) Since $\partial\Omega$ is a compact $C^{1,1}$ hypersurface, it has
positive reach \cite[\S4]{Federer1959}, \cite[Ch.~7]{DelfourZolesio}: there is $r>0$ such that every $x$ with $\operatorname{dist}(x,\partial\Omega)<r$ has a unique nearest point $\pi(x)\in\partial\Omega$, and for $z\in\partial\Omega$ and $0<s<r$ the point $z-s\nu(z)$ has distance $s$ to $\partial\Omega$ and nearest point $z$. Moreover, $d$ is $C^{1,1}$ on $\Sigma_{r/2}$ up to $\partial\Omega$ and
\begin{equation*}
  x=\pi(x)-d(x)\,\nu(\pi(x)),\qquad \nabla d(x)=-\nu(\pi(x))
  \qquad\text{for }x\in\Sigma_r .
\end{equation*}
Put $h_\partial:=\min\{r/2,\,1/(4nC_d)\}$, where $C_d$ is the Lipschitz constant of $\nabla d$ on $\Sigma_{r/2}$. This gives (i) and (ii). Moreover, by Rademacher's theorem $\nabla d$ is differentiable a.e.\ in $\Sigma_{r/2}$, with $|D^2d|\le C_d$, so $|\Delta d|=|\operatorname{tr}D^2d|\le\sum_i|\partial_{ii}d|\le nC_d$ a.e. It also shows that $\Psi$ maps $\partial\Omega\times(0,h_\partial)$ bijectively onto $\Sigma_{h_\partial}$, with inverse $(\pi,d)$. Both maps are Lipschitz by (i), since $\pi(x)=x-d(x)\nabla d(x)$; this is (iii).

(iv) Since $|\nabla d|=1$, the coarea formula \cite[Thm.~2.93]{AFP} gives
$\int_{\Sigma_t}f\,dx=\int_0^t\int_{\{d=s\}}f\,d\mathcal H^{n-1}\,ds$, and by
(iii), $\Psi(\cdot,s)=\mathrm{id}-s\nu$ maps $\partial\Omega$ bi-Lipschitz onto
$\{d=s\}$. The area formula \cite[Thm.~2.91]{AFP} therefore gives \eqref{eq:area}, with $J(z,s)=|\det(I-s\,d\nu(z))|$ the tangential Jacobian of $\Psi(\cdot,s)$. Here the tangential differential $d\nu(z):T_z\partial\Omega\to T_z\partial\Omega$ exists for a.e.\ $z$ and has norm at most $C_d$, so the singular values of $I-s\,d\nu(z)$ lie in $[1-C_ds,1+C_ds]$. Hence $(1-C_ds)^{n-1}\le J\le(1+C_ds)^{n-1}$, and
$|J-1|\le2nC_ds\le\frac12$ since $nC_ds\le\frac14$.
\end{proof}

\begin{assumption}[Transversal nondegeneracy]\label{ass:T}
$\partial\Omega$ is of class $C^{1,1}$, and there are $c>0$ and
$h\in(0,h_\partial]$ such that
\begin{equation}\label{eq:T}
  \Phi(x,p)\ge c\,|p\cdot\nabla d(x)|
  \qquad\text{for all }x\in\Sigma_h,\ p\in\mathbb R^n .
\end{equation}
\end{assumption}

By Lemma~\ref{lem:normal}(ii), $\nabla d(x)=-\nu(\pi(x))$. Thus \eqref{eq:T}
asks that $\Phi$ controls the variation in the direction normal to
$\partial\Omega$ at the nearest boundary point, while coercivity in all
tangential directions may deteriorate completely as $x\to\partial\Omega$. 

We mention that the mechanism behind the results of this section is one-dimensional. For smooth $u$ and $z\in\partial\Omega$, the fundamental theorem of calculus along
the normal segment $s\mapsto z-s\nu(z)$ gives
\begin{equation*}
  |u(z-s\nu(z))-u(z-s'\nu(z))|\le\int_s^{s'}|\nabla d\cdot\nabla u|\,(z-t\nu(z))\,dt ,
\end{equation*}
and only the normal derivative $\nabla d\cdot\nabla u$ appears. Integrating
over $z\in\partial\Omega$, the right-hand side is controlled by the normal
variation of $u$ in the layer $\{s<d<s'\}$, which by \eqref{eq:T} is bounded
by $TV_\Phi(u)/c$, however badly $\Phi$ degenerates tangentially. Hence the
restrictions of $u$ to the parallel surfaces $\{d=s\}$ form a Cauchy family in
$L^1$ as $s\downarrow0$, and their limit is the trace (Theorem~\ref{thm:trace}).
The same estimate, integrated over $s\in(0,\rho)$, shows that the $L^1$-mass of
$u$ in the collar $\Sigma_\rho$ is of order $\rho$
(Corollary~\ref{cor:collar}). No mass can therefore concentrate at the
boundary, and compactness in $L^1(\Omega)$ follows from compactness in
$BV_{\rm loc}(\Omega)$ in the interior (Theorem~\ref{thm:compactL1}). The rest
of this section makes this rigorous for $u\in BV_\Phi(\Omega)$, where
$\nabla u$ is only a measure and the parallel surfaces are curved. First, however, let us exemplify that even though the carrying assumptions of this paper are satisfied, the space $BV_\Phi(\Omega)$ might be richer than $BV(\Omega)$.

\begin{example}[$BV_\Phi(\Omega)\neq BV(\Omega)$]\label{ex:BVneqBVP}
Let $\Omega=B_1(0)\subset\mathbb R^2$ and
\begin{equation*}
\Phi(x,p)=|x\cdot p|+(1-|x|)|p|.
\end{equation*}
Then $\Phi$ satisfies Assumption~\ref{ass:finsler}. Since $|x\cdot p|=|x|\,|p\cdot\nabla d(x)|$ and $|x|\ge\frac12$ on $\Sigma_{1/2}\supset\Sigma_{h_\partial}$, Assumption~\ref{ass:T} holds with $c=\frac12$ and $h=h_\partial$.

Choose a nonzero $\psi\in C_c^\infty((1,2))$ and define, in polar coordinates,
\begin{equation*}
u(r,\theta)=\sum_{k=2}^\infty
\frac{1}{k^2}\psi(2^k(1-r))\sin(2^{2k}\theta).
\end{equation*}
The summands have disjoint supports in annuli approaching $\partial\Omega$. Writing $u_k$ for the $k$-th summand and noting that $|\operatorname{supp} u_k| \leq 2\pi\, 2^{-k}$, direct calculation gives
\begin{equation*}
\int_\Omega |\partial_r u_k|\,dx\le\frac{C}{k^2},
\qquad
\int_\Omega \frac{|\partial_\theta u_k|}{r}\,dx
\asymp\frac{2^k}{k^2}.
\end{equation*}
Since $1-r\asymp 2^{-k}$ on $\operatorname{supp}u_k$,
\begin{equation*}
TV(u)=\infty,
\qquad
TV_\Phi(u)
\le C\sum_{k=2}^\infty\frac1{k^2}<\infty.
\end{equation*}
Thus $u\in BV_\Phi(\Omega)\setminus BV(\Omega)$, showing that transversal nondegeneracy does not prevent infinite tangential variation near the boundary.
\end{example}

\subsubsection*{Variation in the normal direction}

Fix $u\in BV_\Phi(\Omega)$. By \eqref{eq:T} and Corollary~\ref{cor:directional}
with $\zeta=\nabla d$, the \emph{normal variation} $D_\perp u:=\nabla d\cdot Du$
satisfies
\begin{equation}\label{eq:Dnfinite}
  |D_\perp u|(\Sigma_h)\le\frac{TV_\Phi(u)}{c}.
\end{equation}
Using the notation from Lemma \ref{lem:normal}, we define the finite measure $\mu$ on $\partial\Omega\times(0,h)$ by
\begin{equation*}
  \mu(E):=|D_\perp u|\bigl(\Psi(E)\bigr)+nC_d\int_{\Psi(E)}|u|\,dx
\end{equation*}
for Borel $E\subset\partial\Omega\times(0,h)$, so that
$\mu(\partial\Omega\times(0,h))\le TV_\Phi(u)/c+nC_d\|u\|_{L^1(\Omega)}$. 

Let $v:=u\circ\Psi$ and $w:=J\,v$ on $\partial\Omega\times(0,h)$, and write $v_s:=v(\cdot,s)$ and $w_s:=w(\cdot,s)$. Thus $v_s$ is $u$ on the parallel surface $\{d=s\}$, pulled back to $\partial\Omega$ along the normals, and $w_s$ is the corresponding density. By the area formula, $\int_B w_s\,d\mathcal H^{n-1}=\int_{\Psi(B,s)}u\,d\mathcal H^{n-1}$ for Borel $B\subset\partial\Omega$. By \eqref{eq:area}, $w_s\in L^1(\partial\Omega)$ for a.e.\ $s$, with
\begin{equation}\label{eq:slices}
  \int_0^t\|w_s\|_{L^1(\partial\Omega)}\,ds=\|u\|_{L^1(\Sigma_t)}
  \qquad(0<t\le h).
\end{equation}
Since $w_s$ is only defined for a.e.\ $s$, we work with the Lebesgue points of $s\mapsto w_s$: let $S\subset(0,h)$ be the set of $s$ with
$\frac1{2\delta}\int_{s-\delta}^{s+\delta}\|w_t-w_s\|_{L^1(\partial\Omega)}\,dt\to0$
as $\delta\downarrow0$. By the Lebesgue differentiation theorem for the
$L^1(\partial\Omega)$-valued map $s\mapsto w_s$, $S$ has full measure.

\subsection{Traces}
The following estimate is the one used for the smooth case in
\cite[Ch.~2]{Giusti}. It involves only the normal variation, and since
$D_\perp u$ is a finite measure on $\Sigma_h$, it can be proved without
approximation.

\begin{lemma}[Normal oscillation]\label{lem:osc}
Assume Assumption \ref{ass:T}, let $u \in BV_\Phi(\Omega)$, and let $\mu, w_s, S$ be as above. For $s<s'$ in $S$ and every relatively open $B\subset\partial\Omega$,
\begin{equation}\label{eq:osc}
  \|w_s-w_{s'}\|_{L^1(B)}\le\mu\bigl(B\times[s,s']\bigr).
\end{equation}
Consequently, there is $T\in L^1(\partial\Omega)$ such that, for every $s\in S$
and every relatively open $B\subset\partial\Omega$,
\begin{equation}\label{eq:rate}
  \|w_s-T\|_{L^1(B)}\le\mu\bigl(B\times(0,s]\bigr).
\end{equation}
\end{lemma}

\begin{proof}
Let $\phi$ be a Lipschitz function on $\partial\Omega$ with $|\phi|\le1$ and
compact support in $B$. For small $\delta>0$, let $\theta_\delta$ be the piecewise
linear function equal to $1$ on $[s,s']$, to $0$ outside $(s-\delta,s'+\delta)$,
and affine in between. The function $\psi:=(\phi\circ\pi)\,(\theta_\delta\circ d)$, extended by zero outside $\Sigma_h$, is Lipschitz, $|\psi|\le1$, and its support lies in the compact set $K_\delta:=\Psi(\operatorname{supp}\phi\times[s-\delta,s'+\delta])\subset\Omega$. Since $u\in BV_{\rm loc}(\Omega)$ by Proposition~\ref{prop:rep}, mollifying the Lipschitz field $\psi\nabla d$ shows that
\begin{equation*}
  \int_\Omega u\operatorname{div}(\psi\nabla d)\,dx=-\int_\Omega\psi\,dD_\perp u .
\end{equation*}
Here $\operatorname{div}(\psi\nabla d)=(\phi\circ\pi)\,(\theta_\delta'\circ d)
+\psi\,\Delta d$ a.e. Indeed, $|\nabla d|=1$, and $\phi\circ\pi$ is constant
along the normal segments $t\mapsto x+t\nabla d(x)$ by
Lemma~\ref{lem:normal}(iii), so its derivative in the direction $\nabla d$
vanishes. Using $|\Delta d|\le nC_d$ and $|\psi|\le\mathbf 1_{K_\delta}$, we
obtain
\begin{equation*}
  \int_\Omega u\,(\phi\circ\pi)\,(\theta_\delta'\circ d)\,dx
  =-\int_\Omega\psi\,dD_\perp u-\int_\Omega u\,\psi\,\Delta d\,dx
  \le\mu\bigl(B\times[s-\delta,s'+\delta]\bigr).
\end{equation*}
To evaluate the left-hand side, apply \eqref{eq:area} to
$f:=u\,(\phi\circ\pi)\,(\theta_\delta'\circ d)\in L^1(\Sigma_h)$. Since
$\pi(\Psi(z,t))=z$ and $d(\Psi(z,t))=t$ by Lemma~\ref{lem:normal}(iii),
\begin{equation*}
  f\bigl(\Psi(z,t)\bigr)\,J(z,t)=\theta_\delta'(t)\,\phi(z)\,v(z,t)\,J(z,t)
  =\theta_\delta'(t)\,\phi(z)\,w_t(z),
\end{equation*}
so that, with $\langle\phi,w_t\rangle:=\int_{\partial\Omega}\phi\,w_t\,d\mathcal H^{n-1}$,
\begin{equation*}
  \int_\Omega u\,(\phi\circ\pi)\,(\theta_\delta'\circ d)\,dx
  =\int_0^h\theta_\delta'(t)\,\langle\phi,w_t\rangle\,dt
  =\frac1\delta\int_{s-\delta}^{s}\langle\phi,w_t\rangle\,dt
  -\frac1\delta\int_{s'}^{s'+\delta}\langle\phi,w_t\rangle\,dt ,
\end{equation*}
because $\theta_\delta'=1/\delta$ on $(s-\delta,s)$, $\theta_\delta'=-1/\delta$ on
$(s',s'+\delta)$, and $\theta_\delta'=0$ elsewhere.
As $\delta\downarrow0$, these averages converge to $\langle\phi,w_s\rangle$ and
$\langle\phi,w_{s'}\rangle$, since $s,s'\in S$, while the right-hand side
decreases to $\mu(B\times[s,s'])$. Replacing $\phi$ by $-\phi$ gives
\begin{equation*}
  \Bigl|\int_B\phi\,(w_s-w_{s'})\,d\mathcal H^{n-1}\Bigr|\le\mu\bigl(B\times[s,s']\bigr).
\end{equation*}
Since $|\lambda|(B)=\sup\{\int\phi\,d\lambda:\phi\in C_c(B),\,|\phi|\le1\}$ for
$\lambda:=(w_s-w_{s'})\mathcal H^{n-1}$ \cite[Prop.~1.47]{AFP}, and Lipschitz
functions with compact support in $B$ and values in $[-1,1]$ are uniformly dense
in this class, \eqref{eq:osc} follows.

Given $\varepsilon>0$, choose $\sigma>0$ with $\mu(\partial\Omega\times(0,\sigma])<\varepsilon$, which is possible since $\mu$ is finite and the sets $\partial\Omega\times(0,\sigma]$ decrease to the empty set. By \eqref{eq:osc} with $B=\partial\Omega$, $\|w_s-w_{s'}\|_{L^1(\partial\Omega)}<\varepsilon$ for all $s<s'$ in $S\cap(0,\sigma)$. Hence $(w_s)$ is Cauchy in $L^1(\partial\Omega)$ as
$s\downarrow0$ in $S$, and by completeness $w_s\to T$ for some $T\in L^1(\partial\Omega)$. Finally, for $t<s$ in $S$, \eqref{eq:osc} gives
$\|w_t-w_s\|_{L^1(B)}\le\mu(B\times[t,s])\le\mu(B\times(0,s])$, and letting
$t\downarrow0$ in $S$ yields \eqref{eq:rate}.
\end{proof}

\begin{theorem}[Trace]\label{thm:trace}
Assume that Assumption~\ref{ass:T} holds. There are a constant $C_{\rm Tr}=C_{\rm Tr}(\Omega,\Phi)$ and a linear map $\operatorname{Tr}:BV_\Phi(\Omega)\to L^1(\partial\Omega;\mathcal H^{n-1})$ such that for every $u\in BV_\Phi(\Omega)$:
\begin{enumerate}
\item[(i)] $\displaystyle\int_{\partial\Omega}|\operatorname{Tr}u|\,
  d\mathcal H^{n-1}\le C_{\rm Tr}\bigl(\|u\|_{L^1(\Omega)}+TV_\Phi(u)\bigr)$;
\item[(ii)] for $\mathcal H^{n-1}$-a.e.\ $z\in\partial\Omega$,
  \begin{equation}\label{eq:lebesgue}
    \lim_{\rho\downarrow0}\ \frac{1}{\rho^{\,n}}
      \int_{\Omega\cap B_\rho(z)}\bigl|u(x)-\operatorname{Tr}u(z)\bigr|\,dx\;=\;0 ;
  \end{equation}
\item[(iii)] $\operatorname{Tr}u$ is the unique element of
  $L^1(\partial\Omega;\mathcal H^{n-1})$ satisfying \eqref{eq:lebesgue};
\item[(iv)] if $u\in BV(\Omega)$, then $\operatorname{Tr}u$ coincides with the
  classical $BV$ trace \cite[Thm.~3.87]{AFP};
\item[(v)] (normal convergence) $|D_\perp u|(\Sigma_h)\le TV_\Phi(u)/c$ and, for
  a.e.\ $s\in(0,h)$, with $w_s=J(\cdot,s)\,u(\Psi(\cdot,s))$,
  \begin{equation}\label{eq:trrate}
    \int_{\partial\Omega}\bigl|w_s-\operatorname{Tr}u\bigr|\,d\mathcal H^{n-1}
    \le|D_\perp u|(\{d\le s\})+nC_d\,\|u\|_{L^1(\{d\le s\})}
    =:\varepsilon_u(s).
  \end{equation}
  Here $\varepsilon_u$ is nondecreasing, and $\varepsilon_u(s)\to0$ as
  $s\downarrow0$. In particular, there is a set $S\subset(0,h)$ of full measure
  such that
  \begin{equation*}
    \|u(\Psi(\cdot,s))-\operatorname{Tr}u\|_{L^1(\partial\Omega)}\longrightarrow0
    \qquad\text{as }s\downarrow0,\ s\in S.
  \end{equation*}
\end{enumerate}
\end{theorem}

\begin{proof}
Let $T$ be as in Lemma~\ref{lem:osc}, and put $\operatorname{Tr}u:=T$.

\emph{Step 1: the estimate (i).} For $s\in S$, \eqref{eq:rate} with
$B=\partial\Omega$ gives $\|T\|_{L^1(\partial\Omega)}\le\|w_s\|_{L^1(\partial\Omega)}+\mu(\partial\Omega\times(0,h))$. Averaging over $s\in(0,h)$ and using \eqref{eq:slices},
\begin{equation*}
  \|T\|_{L^1(\partial\Omega)}\le\frac1h\|u\|_{L^1(\Omega)}
  +\frac{TV_\Phi(u)}{c}+nC_d\|u\|_{L^1(\Omega)} ,
\end{equation*}
which is (i) with $C_{\rm Tr}:=\max\{1/h+nC_d,\,1/c\}$.

\emph{Step 2: the Lebesgue-point property.} For $z\in\partial\Omega$ and
$0<\rho<h$, let $B_\rho:=B_\rho(z)\cap\partial\Omega$ and
$Q_\rho:=\Psi(B_\rho\times(0,\rho))$. On $Q_\rho$,
\begin{equation*}
  |u(x)-T(z)|\le|u(x)-T(\pi(x))|+|T(\pi(x))-T(z)| ,
\end{equation*}
and we show that both functions on the right have vanishing averages over $Q_\rho$ for a.e.\ $z\in\partial\Omega$.

For $|u-T\circ\pi|$, \eqref{eq:area} gives
\begin{equation*}
  \int_{Q_\rho}|u-T\circ\pi|\,dx=\int_0^\rho\!\!\int_{B_\rho}|w_s-J(\cdot,s)\,T|\,d\mathcal H^{n-1}\,ds ,
\end{equation*}
and $|w_s-JT|\le|w_s-T|+2nC_ds\,|T|$. Hence, by \eqref{eq:rate}, for $\rho<\delta<h$,
\begin{equation*}
  \frac1{\rho^{\,n}}\int_{Q_\rho}|u-T\circ\pi|\,dx
  \le\frac{\bar\mu_\delta(B_\rho)}{\rho^{\,n-1}}
   +nC_d\,\rho\,\frac{\|T\|_{L^1(B_\rho)}}{\rho^{\,n-1}} ,
\end{equation*}
where $\bar\mu_\delta(A):=\mu(A\times(0,\delta])$ defines a finite Borel measure
on $\partial\Omega$. Since $\partial\Omega$ is compact and locally the graph of
a Lipschitz function, there is $C_\partial$ with $\mathcal H^{n-1}(B_\rho(z)\cap\partial\Omega)\le C_\partial\rho^{\,n-1}$ for all $z\in\partial\Omega$ and $\rho>0$. By the Besicovitch derivation theorem
\cite[Thm.~2.22]{AFP}, applied to $\bar\mu_\delta$ and $\mathcal H^{n-1}$
restricted to $\partial\Omega$,
\begin{equation*}
  \limsup_{\rho\downarrow0}\frac{\bar\mu_\delta(B_\rho)}{\rho^{\,n-1}}
  \le C_\partial f_\delta(z)\qquad\text{for a.e.\ }z\in\partial\Omega ,
\end{equation*}
where $f_\delta$ is the density of the absolutely continuous part of $\bar\mu_\delta$. We get that $\int_{\partial\Omega}f_\delta\,d\mathcal H^{n-1}\le\mu(\partial\Omega\times(0,\delta])\to0$ as $\delta \rightarrow 0$. Taking $\delta=1/j$, the functions $f_{1/j}$ tend to $0$ in $L^1(\partial\Omega)$, hence $\mathcal H^{n-1}$-a.e.\ along a subsequence $(j_k)$. Discarding countably many null sets, we obtain for a.e.\ $z\in\partial\Omega$ and every $k$ that the $\limsup$ of the $\bar\mu_\delta$-term is at most $C_\partial f_{1/j_k}(z)$, and letting
$k\to\infty$ shows that it vanishes. The remaining term tends to zero at every Lebesgue point $z$ of $T$ \cite[Cor.~2.23]{AFP}, since there
\begin{align*}
  \frac{\|T\|_{L^1(B_\rho)}}{\rho^{\,n-1}} &= \frac{\mathcal{H}^{n-1}(B_\rho)}{\rho^{n-1}}\cdot\frac{1}{\mathcal{H}^{n-1}(B_\rho)}\int_{B_\rho}|T|\,d\mathcal{H}^{n-1} \\
  &\le C_\partial\Bigl(|T(z)|+\frac{1}{\mathcal H^{n-1}(B_\rho)}\int_{B_\rho}|T-T(z)|\,d\mathcal H^{n-1}\Bigr)
\end{align*}
is bounded as $\rho\downarrow0$.

For $|T\circ\pi-T(z)|$, \eqref{eq:area} and $J\le2$ give
\begin{align*}
  \frac1{\rho^{\,n}}\int_{Q_\rho}|T(\pi(x))-T(z)|\,dx
  &\le\frac{2}{\rho^{\,n-1}}\int_{B_\rho}|T-T(z)|\,d\mathcal H^{n-1}\\
  &\le\frac{2C_\partial}{\mathcal H^{n-1}(B_\rho)}\int_{B_\rho}|T-T(z)|\,d\mathcal H^{n-1}
  \longrightarrow0
\end{align*}
at every Lebesgue point $z$ of $T$. Together, for a.e.\ $z\in\partial\Omega$,
\begin{equation}\label{eq:Qattain}
  \lim_{\rho\downarrow0}\frac1{\rho^{\,n}}\int_{Q_\rho}|u-T(z)|\,dx=0 .
\end{equation}
Finally, if $2\rho<h$ and $x\in\Omega\cap B_\rho(z)$, then $d(x)\le|x-z|<\rho$ and $|\pi(x)-z|\le d(x)+|x-z|<2\rho$, so $x=\Psi(\pi(x),d(x))\in Q_{2\rho}$. Thus $\Omega\cap B_\rho(z)\subset Q_{2\rho}$, and \eqref{eq:Qattain} gives \eqref{eq:lebesgue}.

\emph{Step 3: uniqueness and the remaining claims.} For $z\in\partial\Omega$ and
$0<\rho<2h_\partial$, the point $\Psi(z,\rho/2)$ has distance $\rho/2$ to
$\partial\Omega$ by Lemma~\ref{lem:normal}(iii). Hence $B_{\rho/2}(\Psi(z,\rho/2))\subset\Omega\cap B_\rho(z)$, and $|\Omega\cap B_\rho(z)|\ge|B_{\rho/2}|=2^{-n}|B_1|\,\rho^{\,n}$. Therefore, if $T,\tilde T\in L^1(\partial\Omega)$ both satisfy \eqref{eq:lebesgue} at a common point $z$, then
\begin{equation*}
  2^{-n}|B_1|\,|T(z)-\tilde T(z)|
  \;\le\;\frac1{\rho^{\,n}}\int_{\Omega\cap B_\rho(z)}
    \bigl(|u-T(z)|+|u-\tilde T(z)|\bigr)\,dx\;\longrightarrow\;0 ,
\end{equation*}
so $T=\tilde T$ $\mathcal H^{n-1}$-a.e.; this is (iii). If $u_1,u_2\in
BV_\Phi(\Omega)$ and $a,b\in\mathbb R$, then by the triangle inequality
$a\operatorname{Tr}u_1+b\operatorname{Tr}u_2$ satisfies \eqref{eq:lebesgue}
for $au_1+bu_2$ at $\mathcal H^{n-1}$-a.e.\ $z$, so it equals
$\operatorname{Tr}(au_1+bu_2)$ by (iii). Hence $\operatorname{Tr}$ is linear.

(iv) By Proposition~\ref{prop:rep}, $BV(\Omega)\subset BV_\Phi(\Omega)$. The
classical $BV$ trace satisfies \eqref{eq:lebesgue} \cite[Thm.~3.87]{AFP};
conclude by (iii).

(v) The first claim is \eqref{eq:Dnfinite}, and \eqref{eq:trrate} is
\eqref{eq:rate} with $B=\partial\Omega$, since $\Psi(\partial\Omega\times(0,s])=\{d\le s\}$. Moreover, $\varepsilon_u(s)\to0$,
since $|D_\perp u|$ and $|u|\,dx$ are finite measures on $\Sigma_h$ and the sets
$\{d\le s\}$ decrease to the empty set. Finally, $v_s-T=\bigl(w_s-T+(1-J)T\bigr)/J$ with $J\ge\frac12$ and $|1-J|\le2nC_d s$, so $\|v_s-T\|_{L^1(\partial\Omega)}\le2\varepsilon_u(s)+4nC_d s\|T\|_{L^1(\partial\Omega)}$
for $s\in S$, which tends to $0$ as $s\downarrow0$.
\end{proof}

\begin{corollary}[Vanishing trace]\label{cor:zerotrace}
Assume that Assumption~\ref{ass:T} holds, and let $v\in BV_\Phi(\Omega)$ satisfy
\begin{equation*}
  \liminf_{\rho\downarrow0}\frac1\rho\|v\|_{L^1(\Sigma_\rho)}=0 .
\end{equation*}
Then $\operatorname{Tr}v=0$.
\end{corollary}

\begin{proof}
Let $0<t<h$ and $w_s:=J(\cdot,s)\,v(\Psi(\cdot,s))$. By Theorem~\ref{thm:trace}(v) and the triangle inequality, $\|\operatorname{Tr}v\|_{L^1(\partial\Omega)}\le\|w_s\|_{L^1(\partial\Omega)}+\varepsilon_v(t)$ for a.e.\ $s\in(0,t)$. Averaging over $s\in(0,t)$ and using \eqref{eq:slices},
\begin{equation*}
  \|\operatorname{Tr}v\|_{L^1(\partial\Omega)}
  \le\frac1t\|v\|_{L^1(\Sigma_t)}+\varepsilon_v(t).
\end{equation*}
Along a sequence $t\downarrow0$ realizing the $\liminf$, both terms tend to $0$.
\end{proof}

\subsection{Compact embedding}
By \eqref{eq:Phi-localBV}, bounded sets in $BV_\Phi(\Omega)$ are bounded in $BV_{\rm loc}(\Omega)$, so it essentially only remains to control the $L^1$-norm in the collar $\Sigma_\rho$, which the trace theorem does.

\begin{corollary}[Collar estimate]\label{cor:collar}
Assume that Assumption~\ref{ass:T} holds. For all $u\in BV_\Phi(\Omega)$ and
$0<\rho\le h$,
\begin{equation*}
  \|u\|_{L^1(\Sigma_\rho)}\le\rho\Bigl(\|\operatorname{Tr}u\|_{L^1(\partial\Omega)}
  +\frac{TV_\Phi(u)}{c}+nC_d\|u\|_{L^1(\Omega)}\Bigr)
  \le C_0\,\rho\,\|u\|_{BV_\Phi(\Omega)},
\end{equation*}
with $C_0:=C_{\rm Tr}+\max\{1/c,\,nC_d\}$.
\end{corollary}

\begin{proof}
By \eqref{eq:slices}, Theorem~\ref{thm:trace}(v) and the triangle inequality,
\begin{equation*}
  \|u\|_{L^1(\Sigma_\rho)}=\int_0^\rho\|w_s\|_{L^1(\partial\Omega)}\,ds
  \le\int_0^\rho\bigl(\|\operatorname{Tr}u\|_{L^1(\partial\Omega)}+\varepsilon_u(s)\bigr)\,ds ,
\end{equation*}
and $\varepsilon_u(s)\le TV_\Phi(u)/c+nC_d\|u\|_{L^1(\Omega)}$ by
\eqref{eq:Dnfinite}. This is the first inequality. The second follows from
Theorem~\ref{thm:trace}(i).
\end{proof}

\begin{theorem}[Compact embedding into $L^1$]\label{thm:compactL1}
Assume that Assumption ~\ref{ass:T} holds. Then the embedding $BV_\Phi(\Omega)\hookrightarrow L^1(\Omega)$ is compact.
\end{theorem}

\begin{proof}
Let $\|u_k\|_{BV_\Phi(\Omega)}\le C$ for all $k$.

\emph{Interior.} For every open $U\Subset\Omega$, $\|u_k\|_{L^1(U)}+|Du_k|(U)\le C(1+1/c_{\overline U})$ by \eqref{eq:Phi-localBV}, so $(u_k)$ is bounded in $BV_{\rm loc}(\Omega)$. By the compactness theorem in $BV_{\rm loc}$ \cite[Thm.~3.23]{AFP} a subsequence, not relabelled, converges in $L^1_{\rm loc}(\Omega)$ to some $u$.

\emph{Collar.} By Corollary~\ref{cor:collar},
$\|u_k\|_{L^1(\Sigma_\rho)}\le C_0C\rho$ for all $k$ and $\rho\le h$.

Then, to conclude, fix $\rho\in(0,h]$. Since the set $K:=\Omega\setminus\Sigma_\rho$ is a compact subset of $\Omega$, it follows that $\|u_k-u_l\|_{L^1(K)}\to0$ as $k,l\to\infty$ by the interior step, while $\|u_k-u_l\|_{L^1(\Sigma_\rho)}\le\|u_k\|_{L^1(\Sigma_\rho)}+\|u_l\|_{L^1(\Sigma_\rho)}\le2C_0C\rho$. Hence $\limsup_{k,l\to\infty}\|u_k-u_l\|_{L^1(\Omega)}\le2C_0C\rho$, and since $\rho$ is arbitrary, $(u_k)$ is Cauchy in $L^1(\Omega)$.
\end{proof}

\begin{corollary}
[Poincar\'e--Wirtinger]\label{lem:poincare-wirtinger}
Assume that Assumption \ref{ass:T} holds. Then there exists $C>0$ such that
\begin{equation*}
  \|u-u_\Omega\|_{L^1(\Omega)}\le C\,TV_\Phi(u)
  \qquad\text{for all }u\in BV_\Phi(\Omega),
\end{equation*}
where $u_\Omega$ denotes the mean value of $u$ over $\Omega$.
\end{corollary}

\begin{proof}
If not, there are $u_k\in BV_\Phi(\Omega)$ with $(u_k)_\Omega=0$, $\|u_k\|_{L^1}=1$ and $TV_\Phi(u_k)\to0$. By Theorem~\ref{thm:compactL1}, a subsequence converges in $L^1(\Omega)$ to some $u$ with $u_\Omega=0$ and $\|u\|_{L^1}=1$. By lower semicontinuity, $TV_\Phi(u)=0$. Since $\Phi$ is bounded below by $c_K|p|$ on each compact $K\subset\Omega$, $|Du|=0$ in $\Omega$, so $u$ is constant because $\Omega$ is connected. Its mean is zero, so $u=0$, a contradiction.
\end{proof}

\section{Approximation by smooth functions}\label{sec:approx}

For $u\in BV_\Phi(\Omega)$ we write, as in Proposition~\ref{prop:rep}, $Du=\tau_u|Du|$ with $|\tau_u|=1$ $|Du|$-a.e.

\subsection{A Meyers--Serrin theorem}

We write
\begin{equation*}
  W^{1,1}_\Phi(\Omega):=\Bigl\{g\in W^{1,1}_{\rm loc}(\Omega)\cap L^1(\Omega):\
    \int_\Omega\Phi(x,\nabla g)\,dx<\infty\Bigr\}.
\end{equation*}
Since $\Phi(x,\cdot)$ is sublinear, this is a vector space, and since $Dg=\nabla g\,dx$, Proposition~\ref{prop:rep} gives $W^{1,1}_\Phi(\Omega)\subset BV_\Phi(\Omega)$ with $TV_\Phi(g)=\int_\Omega\Phi(x,\nabla g)\,dx$. Note that this class is not contained in $W^{1,1}(\Omega)$ in general.

We use repeatedly the following consequence of \eqref{eq:support}: for
$x\in\overline\Omega$, a finite positive measure $\mu$ and a bounded Borel
map $q$,
\begin{equation}\label{eq:jensen}
  \Phi\Bigl(x,\int q\,d\mu\Bigr)\le\int\Phi(x,q)\,d\mu .
\end{equation}
Indeed, for $a\in B^\circ_\Phi(x)$, $a\cdot\int q\,d\mu=\int a\cdot q\,d\mu
\le\int\Phi(x,q)\,d\mu$. The inequality is established by taking the maximum over $a$.

\begin{theorem}[Strict approximation]\label{thm:meyersserrin}
Let $u\in BV_\Phi(\Omega)$. There are $u_k\in C^\infty(\Omega)\cap W^{1,1}_\Phi(\Omega)$ such that
\begin{enumerate}
\item[(i)] $u_k\to u$ in $L^1(\Omega)$ and $TV_\Phi(u_k)\to TV_\Phi(u)$;
\item[(ii)] $|Du_k|(U)\to|Du|(U)$ for every open $U\Subset\Omega$ with
  $|Du|(\partial U)=0$;
\item[(iii)] if Assumption~\ref{ass:T} holds, then $\operatorname{Tr}u_k=\operatorname{Tr}u$
  for all $k$.
\end{enumerate}
\end{theorem}

The idea of the proof largely follows Anzellotti and Giaquinta~\cite{AG}: split $u$ into pieces supported in bands approaching $\partial\Omega$, and smooth each piece by mollification. Mollification spreads the variation of $u$ located at a point $y$ over nearby points $x$, where it is weighted by $\Phi(x,\cdot)$ instead of $\Phi(y,\cdot)$. In the classical setting this discrepancy is controlled by a single small error, multiplied by the finite total variation $|Du|(\Omega)$. Here $|Du|(\Omega)$ may be infinite, so the discrepancy must instead be small \emph{relative to} $\Phi$ itself. This is possible because $\Phi$ is bounded from below in each band, so it suffices to mollify at a smaller radius the closer the band lies to $\partial\Omega$. The details are given in Appendix~\ref{app:proofs}.

\begin{corollary}[Density]\label{cor:density}
$C^\infty(\Omega)\cap W^{1,1}_\Phi(\Omega)$ is dense in $BV_\Phi(\Omega)$ with
respect to $\Phi$-strict convergence, i.e.\ $u_k\to u$ in $L^1(\Omega)$ and
$TV_\Phi(u_k)\to TV_\Phi(u)$. Under Assumption~\ref{ass:T} the approximants can
be chosen with the same trace as $u$.
\end{corollary}

\subsection{Reshetnyak continuity}

In $BV(\Omega)$, Reshetnyak's theorem \cite[Thm.~2.39]{AFP} concerns integrands
bounded on $\Omega\times S^{n-1}$. In $BV_\Phi(\Omega)$ the measure $|Du|$ need
not be finite, so we consider integrands controlled by $\Phi$. Assume $f:\Omega\times\mathbb R^n\to\mathbb R$ continuous, positively $1$-homogeneous in the second variable, with
\begin{equation}\label{eq:f-growth}
  |f(x,p)|\le C_f\,\Phi(x,p)\qquad\text{for all }x\in\Omega,\ p\in\mathbb R^n .
\end{equation}
By \eqref{eq:Phi-representation}, $\int_\Omega|f(x,\tau_u)|\,d|Du|\le C_f\,TV_\Phi(u)$ for such $f$, and by \eqref{eq:f-growth}, $f$ must degenerate wherever $\Phi$ does. In particular, $f=\Phi$ satisfies this growth condition, as does $f(x,p) = \psi(x)\Phi(x,p)$, with $\psi\in C_b(\Omega)$.

\begin{corollary}[Reshetnyak continuity]\label{cor:reshetnyak}
Let $u\in BV_\Phi(\Omega)$ and let $u_k$ be as in
Theorem~\ref{thm:meyersserrin}. Then for every $f$ as above,
\begin{equation*}
  \int_\Omega f(x,\nabla u_k)\,dx\ \longrightarrow\ \int_\Omega f(x,\tau_u)\,d|Du| .
\end{equation*}
\end{corollary}

\begin{proof}
\emph{Interior.} Let $U\Subset\Omega$ be open with $|Du|(\partial U)=0$. Since
$u_k\to u$ in $L^1(U)$ and $|Du_k|(U)\to|Du|(U)$ by
Theorem~\ref{thm:meyersserrin}(ii), $Du_k\rightharpoonup^*Du$ in $\mathcal M(U;\mathbb R^n)$ with convergence of total variations. As $f$ is bounded on $U\times S^{n-1}$ by $C_f\Lambda_\Phi$, Reshetnyak's theorem \cite[Thm.~2.39]{AFP} gives
\begin{equation}\label{eq:resh-U}
  \int_Uf(x,\nabla u_k)\,dx\ \longrightarrow\ \int_Uf(x,\tau_u)\,d|Du| .
\end{equation}

\emph{Boundary layer.} Let $\varepsilon>0$ and write $U_t:=\{x\in\Omega:d(x)>t\}$.
Since $\int_\Omega\Phi(x,\tau_u)\,d|Du|=TV_\Phi(u)<\infty$ and the collars
$\Omega\setminus U_t=\{x\in\Omega:d(x)\le t\}$ shrink to the empty set as
$t\downarrow0$, continuity from above of this finite measure gives
\begin{equation}\label{eq:est-phi}
  \int_{\Omega\setminus U_t}\Phi(x,\tau_u)\,d|Du|<\varepsilon
\end{equation}
for all sufficiently small $t>0$. Moreover, since $d$ is continuous,
$\partial U_t\subset\{d=t\}$, and these sets are disjoint for different $t$. For
$t\ge s>0$ they all lie in the compact set $\{d\ge s\}\subset\Omega$, on which
$|Du|$ is finite. As a finite measure gives positive mass to at most countably
many disjoint sets, $|Du|(\{d=t\})>0$ for at most countably many $t\ge s$.
Taking $s=1/j$, $j\in\mathbb N$, the same holds for $t>0$. Hence we can choose
$t>0$ such that $U:=U_t$ satisfies $|Du|(\partial U)=0$ and $\int_{\Omega\setminus U}\Phi(x,\tau_u)\,d|Du|<\varepsilon$. Applying \eqref{eq:resh-U} with $f=\Phi$ and using $TV_\Phi(u_k)\to TV_\Phi(u)$,
\begin{equation}\label{eq:est-r-coll}
  \int_{\Omega\setminus U}\Phi(x,\nabla u_k)\,dx
  =TV_\Phi(u_k)-\int_U\Phi(x,\nabla u_k)\,dx
  \longrightarrow\int_{\Omega\setminus U}\Phi(x,\tau_u)\,d|Du|<\varepsilon .
\end{equation}
Splitting $\Omega=U\cup(\Omega\setminus U)$ and using the triangle inequality,
\begin{align*}
  \Bigl|\int_\Omega f(x,\nabla u_k)\,dx-\int_\Omega f(x,\tau_u)\,d|Du|\Bigr|
  &\le\Bigl|\int_U f(x,\nabla u_k)\,dx-\int_U f(x,\tau_u)\,d|Du|\Bigr|\\
  &\quad+\int_{\Omega\setminus U}|f(x,\nabla u_k)|\,dx\\
        &\quad+\int_{\Omega\setminus U}|f(x,\tau_u)|\,d|Du| .
\end{align*}
The first term on the right tends to zero by \eqref{eq:resh-U}. By \eqref{eq:f-growth}, the second and third terms are bounded by $C_f$ times the left-hand sides of \eqref{eq:est-r-coll} and \eqref{eq:est-phi}, respectively. Hence
\begin{equation*}
  \limsup_{k\to\infty}\Bigl|\int_\Omega f(x,\nabla u_k)\,dx
    -\int_\Omega f(x,\tau_u)\,d|Du|\Bigr|\le 2C_f\varepsilon .
\end{equation*}
Since $\varepsilon>0$ was arbitrary, the result follows.
\end{proof}

\section{The boundary term}\label{sec:boundary}

Throughout this section we will --- in addition to the standing Assumption~\ref{ass:finsler} --- assume that Assumption~\ref{ass:T} is in force. By Lemma~\ref{lem:normal}(i), the outward unit normal $\nu$ is Lipschitz on $\partial\Omega$, so the boundary weight $z\mapsto\Phi(z,\nu(z))$ is continuous on $\partial\Omega$. It can be interpreted as the cost that $\Phi$ assigns to a jump across $\partial\Omega$ with normal $\nu$, and it is the weight produced by the extended dual formulation below. Assumption~\ref{ass:T} gives a lower bound.

\begin{lemma}[Positivity of the boundary weight]\label{lem:weightpos}
$\Phi(z,\nu(z))\ge c$ for all $z\in\partial\Omega$.
\end{lemma}

\begin{proof}
Let $x\to z$ within $\Sigma_h$ in \eqref{eq:T}. Since $\Phi$ is continuous and $\nabla d(x)\to-\nu(z)$ by Lemma~\ref{lem:normal}(i), we get $\Phi(z,p)\ge c\,|p\cdot\nu(z)|$ for all $p$. The result follows by choosing $p=\nu(z)$.
\end{proof}

\subsection{Gauss--Green on $BV_\Phi$}

For $u \in BV(\Omega)$ the Gauss--Green formula \cite[Thm.~3.87]{AFP} expresses $\int_\Omega u \operatorname{div}\varphi$ through the pairing of $\varphi$ with $Du$ and the boundary flux $\varphi\cdot\nu$ weighted by $\operatorname{Tr}u$. We have already established the existence of $\operatorname{Tr}u \in L^1(\partial\Omega)$ for any $u \in BV_\Phi(\Omega)$ (under Assumption \ref{ass:T}), but we cannot guarantee that $|Du|(\Omega)$ is finite. However, as we will see, the admissibility of $\varphi$, i.e. $\Phi^\circ(x,\varphi(x))\le C$ for some constant $C>0$, makes the \textit{pairing} integrable: where $\Phi$ degenerates, $B^\circ_\Phi$ shrinks accordingly, and $|\varphi\cdot\tau_u|\le C\,\Phi(x,\tau_u)$.  

\begin{lemma}[Gauss--Green]\label{lem:gaussgreen}
Let $u\in BV_\Phi(\Omega)$, and let $\varphi\in C(\overline\Omega;\mathbb R^n)$
with $\operatorname{div}\varphi\in L^\infty(\Omega)$ satisfy $\Phi^\circ(x,\varphi(x))\le C$ for all $x\in\Omega$ and some constant
$C>0$. Then $|\varphi\cdot\tau_u|\le C\,\Phi(x,\tau_u)$, so $\varphi\cdot\tau_u\in L^1(|Du|)$, and
\begin{equation}\label{eq:gaussgreen}
  \int_\Omega u\operatorname{div}\varphi\,dx
  =-\int_\Omega\varphi\cdot\tau_u\,d|Du|
   +\int_{\partial\Omega}(\varphi\cdot\nu)\operatorname{Tr}u\,d\mathcal H^{n-1}.
\end{equation}
\end{lemma}

\begin{proof}
    The proof is given in Appendix \ref{app:proofs}.
\end{proof}

\subsection{The extended functional}

Define
\begin{equation}\label{eq:TVbar}
\begin{split}
  \overline{TV}_\Phi(u):=\sup\Bigl\{\int_\Omega u\operatorname{div}\varphi\,dx:\
    &\varphi\in C(\overline\Omega;\mathbb R^n),\ \operatorname{div}\varphi\in L^\infty(\Omega),\\
    &\Phi^\circ(x,\varphi(x))\le1\ \text{for all }x\in\overline\Omega\Bigr\}.
\end{split}
\end{equation}
Here $\operatorname{div}\varphi$ is the distributional divergence. Fields as in \eqref{eq:TVbar} are called \emph{admissible up to the boundary}. They need not be $C^1$ up to $\partial\Omega$, but it suffices that they are continuous there and that $\operatorname{div}\varphi$ is bounded\footnote{We could instead have used the test space $C^1(\overline\Omega, \mathbb R^n)$, but this would have required a slightly stronger factorization assumption on $\Phi$ compared to the one given in Assumption \ref{ass:fact}.}. As a supremum of $L^1$-continuous linear functionals, $\overline{TV}_\Phi$ is $L^1(\Omega)$-lower semicontinuous, and $TV_\Phi\le\overline{TV}_\Phi$. The main result of this section is that the gap is exactly the boundary term:
\begin{equation}\label{eq:decomp}
  \overline{TV}_\Phi(u)=TV_\Phi(u)
  +\int_{\partial\Omega}\Phi\bigl(z,\nu(z)\bigr)\,|\operatorname{Tr}u|\,
    d\mathcal H^{n-1},
  \qquad u\in BV_\Phi(\Omega).
\end{equation}
In other words, $\overline{TV}_\Phi(u)$ is the Finsler variation of the extension of $u$ by zero, whose jump across $\partial\Omega$ has size $|\operatorname{Tr}u|$ and normal $\nu$. Note that at a boundary point $z$, admissibility confines $\varphi(z)$ to the possibly lower-dimensional ball $B^\circ_\Phi(z)$. For the Green weights of Section~\ref{sec:motivation}, where formally $\Phi(z,p)=a(z)\,|p\cdot\nu(z)|$ with $a(z):=\|F[\partial_{\nu_y}G(\cdot,z)]\|_Y$, this ball is the segment $\{t\nu(z):|t|\le a(z)\}$. Admissible fields are normal on $\partial\Omega$, and only their normal component enters the boundary flux, in accordance with the weight $\Phi(z,\nu(z))$ in \eqref{eq:decomp}.

\begin{proposition}[Upper bound]\label{prop:decomp-upper}
For every $u\in BV_\Phi(\Omega)$, $\overline{TV}_\Phi(u)$ is at most the right-hand side of \eqref{eq:decomp}.
\end{proposition}

\begin{proof}
Let $\varphi$ be admissible up to the boundary, i.e.\ $\Phi^\circ(x,\varphi(x))\le1$ for all $x\in\overline\Omega$. By \eqref{eq:gen-CS} and evenness of $\Phi(x,\cdot)$,
$-\varphi\cdot\tau_u\le\Phi(x,\tau_u)$ in $\Omega$ and $|\varphi(z)\cdot\nu(z)|\le\Phi(z,\nu(z))$ on $\partial\Omega$. Inserting these bounds in \eqref{eq:gaussgreen} with $C=1$ and taking the supremum over $\varphi$ gives the claim.
\end{proof}

The reverse inequality requires constructing admissible fields with specific properties near $\partial\Omega$. To this end, we assume that $\Phi$ is factorized.

\begin{assumption}[Factorized integrand]\label{ass:fact}
$\Phi(x,p)=\|A(x)p\|_Z$ for a normed space $Z$ and
$A\in C(\overline\Omega;\mathcal L(\mathbb R^n,Z))$ such that, for every
$f\in Z^*$, the field $x\mapsto A(x)^*f$ has bounded divergence in $\Omega$.
\end{assumption}

Here $A(x)^*:Z^*\to\mathbb R^n$ is the adjoint, $p\cdot A(x)^*f=f(A(x)p)$, and
$\mathcal L(\mathbb R^n,Z)$ carries the operator norm.

\begin{remark}[Factorized integrands]\label{rem:fact}
For $f$ in the closed unit ball $\overline B_{Z^*}$ of $Z^*$ we have
$p\cdot A(x)^*f=f(A(x)p)\le\Phi(x,p)$ for all $p$, so
\begin{equation}\label{eq:fact-ball}
  A(x)^*(\overline B_{Z^*})\subset B^\circ_\Phi(x),
\end{equation}
and by the Hahn--Banach theorem, for every $p$ there is $f\in\overline B_{Z^*}$
with $f(A(x)p)=\Phi(x,p)$. Moreover, $\|A(x)\|\le\Lambda_\Phi$ by
\eqref{eq:Phi-bounds}, and \eqref{eq:interior-pos} means that $A(x)$ is injective
for $x\in\Omega$. We note that Assumption~\ref{ass:fact} covers Example~\ref{ex:Phi}(b)--(d) under mild regularity: (b) $w(x)|p|$ with $Z=\mathbb R^n$ and $w$ Lipschitz; (c) $\sum_iw_i(x)|p_i|$ with $Z=(\mathbb R^n,\|\cdot\|_1)$, $A(x)p=(w_i(x)p_i)_i$ and $\partial_iw_i\in L^\infty(\Omega)$, since then $\operatorname{div}(A^*f)=\sum_if_i\,\partial_iw_i$; and (d) $|A(x)p|$ with $A$ Lipschitz. 

It also covers the Green weights of Section~\ref{sec:motivation}, with $Z=Y$ the data space for $F$ bounded from $L^1(\Omega)$ to $Y$. Indeed, then $F^*:Y^*\to L^\infty(\Omega)$ is bounded, and $A(y)^*f=\nabla v_f(y)$, where $-\Delta v_f=F^*f$ in $\Omega$ and $v_f=0$ on $\partial\Omega$. Hence $\operatorname{div}(A^*f)=-F^*f$ is bounded, and the $W^{2,p}$ estimates for $C^{1,1}$ domains \cite[Lemma~9.17]{GT} with $p>n$, together with Morrey's embedding, bound $\nabla v_f$ in $C^{0,\beta}(\overline\Omega)$ uniformly for $\|f\|_{Y^*}\le1$, so that $A$ is continuous in operator norm. 

For non-factorized $\Phi$, a continuous field with the properties of Step~2 in the proof of Theorem~\ref{thm:decomp} can still be built, e.g.\
$\psi(x)=\sum_k\chi_k(x)P_{B^\circ_\Phi(x)}q_k$ with $P$ the nearest-point projection,
which is continuous since $d_H\bigl(B^\circ_\Phi(x),B^\circ_\Phi(y)\bigr)\le\eta_\Phi(|x-y|)$. The theorem holds
whenever such fields are uniform limits of fields admissible up to the boundary; we
do not know whether this is always the case.
\end{remark}

We are now in a position to prove \eqref{eq:decomp}. In broad strokes, also the reverse inequality follows from Lemma~\ref{lem:gaussgreen}. Indeed, for a field admissible up to the boundary, $\int_\Omega u \operatorname{div}\varphi$ splits into the interior pairing and the boundary flux, which pointwise has the best values $\Phi(x,\tau_u)$ and $\Phi(z,\nu)|\operatorname{Tr}u|$, by \eqref{eq:support} and central symmetry of $B^\circ_\Phi$. To make it rigorous, we must approximate near-optimal fields for the two terms almost independently, the latter in a thin collar with small interior contribution. The technical details are left to an appendix.

\begin{theorem}[Boundary decomposition]\label{thm:decomp}
Assume that Assumption~\ref{ass:fact} holds. Then \eqref{eq:decomp} holds for every $u\in BV_\Phi(\Omega)$.
\end{theorem}

\begin{proof}
    The proof is given in Appendix \ref{app:proofs}.
\end{proof}

\begin{corollary}[Poincar\'e--Friedrichs inequality]\label{cor:equivnorm}
Assume that Assumption~\ref{ass:fact} holds. Then for every $u\in BV_\Phi(\Omega)$
\begin{equation*}
  TV_\Phi(u)\le\overline{TV}_\Phi(u)
  \le TV_\Phi(u)+\Lambda_\Phi\|\operatorname{Tr}u\|_{L^1(\partial\Omega)}
  \le(C_{\rm Tr}\Lambda_\Phi+1)\,\|u\|_{BV_\Phi(\Omega)},
\end{equation*}
so $\|u\|_{L^1(\Omega)}+\overline{TV}_\Phi(u)$ is an equivalent norm on
$BV_\Phi(\Omega)$. Moreover $\overline{TV}_\Phi(u)=0$ only for $u=0$, and there is
$C_P>0$ with
\begin{equation*}
  \|u\|_{L^1(\Omega)}\le C_P\,\overline{TV}_\Phi(u)\qquad\text{for all }u\in BV_\Phi(\Omega).
\end{equation*}
\end{corollary}

\begin{proof}
The inequalities follow from \eqref{eq:decomp}, $\Phi(z,\nu)\le\Lambda_\Phi$ and
Theorem~\ref{thm:trace}(i). If $\overline{TV}_\Phi(u)=0$, then $TV_\Phi(u)=0$, so
$|Du|(U)=0$ for every $U\Subset\Omega$ by \eqref{eq:Phi-localBV}, and $u$ is a
constant $\tilde c$ since $\Omega$ is connected. Constants lie in $BV(\Omega)$, so
$\operatorname{Tr}u=\tilde c$ by Theorem~\ref{thm:trace}(iv), and \eqref{eq:decomp}
with Lemma~\ref{lem:weightpos} gives
$0=|\tilde c|\int_{\partial\Omega}\Phi(z,\nu)\,d\mathcal H^{n-1}\ge|\tilde c|\,c\,
\mathcal H^{n-1}(\partial\Omega)$, so $\tilde c=0$. If the Poincar\'e inequality
failed, there would be $u_k$ with $\|u_k\|_{L^1}=1$ and
$\overline{TV}_\Phi(u_k)\to0$. These are bounded in $BV_\Phi(\Omega)$, so by
Theorem~\ref{thm:compactL1} a subsequence converges in $L^1(\Omega)$ to some $u$
with $\|u\|_{L^1}=1$ and, by lower semicontinuity. By the first part, $u=0$, contradicting $\|u\|_{L^1}=1$.
\end{proof}

\section{Existence of minimizers}\label{sec:existence}

\begin{corollary}[Existence with boundary penalization]\label{cor:existence}
Assume that Assumption~\ref{ass:T} holds, and that Assumption~\ref{ass:fact} holds. Let $Y$ be a Hilbert space, $F:L^1(\Omega)\to Y$ linear and bounded, $g\in Y$ and $\alpha>0$. Then
\begin{equation*}
  \min_{u\in BV_\Phi(\Omega)}\ \frac12\|Fu-g\|_Y^2+\alpha\,\overline{TV}_\Phi(u)
\end{equation*}
has a solution.
\end{corollary}

\begin{proof}
Let $(u_k)$ be a minimizing sequence. Since both terms of the objective are nonnegative and the infimum is finite, $\overline{TV}_\Phi(u_k)$ is bounded, hence
$\|u_k\|_{L^1}$ is bounded by Corollary~\ref{cor:equivnorm}, and so is $\|u_k\|_{BV_\Phi(\Omega)}$, as $TV_\Phi\le\overline{TV}_\Phi$. By Theorem~\ref{thm:compactL1} a subsequence converges in $L^1(\Omega)$ to some $u$. Then $Fu_k\to Fu$ in $Y$, and $\overline{TV}_\Phi(u)\le\liminf_k\overline{TV}_\Phi(u_k)$, so $u$ is a minimizer.
\end{proof}

\begin{corollary}[Existence without boundary penalization]\label{cor:existence-noboundary}
Assume that Assumption \ref{ass:T} holds. Let $Y$, $F$, $g$ and $\alpha$ be as in Corollary~\ref{cor:existence}. Then
\begin{equation*}
  \min_{u\in BV_\Phi(\Omega)}\ \frac12\|Fu-g\|_Y^2+\alpha\,TV_\Phi(u)
\end{equation*}
has a solution. If $F1\ne0$, every minimizing sequence is bounded in $BV_\Phi(\Omega)$.
\end{corollary}

\begin{proof}
Let $(u_k)$ be a minimizing sequence and write $u_k=w_k+c_k$ with
$c_k=(u_k)_\Omega$. Since $TV_\Phi(u_k)$ is bounded, so is $\|w_k\|_{L^1}$ by
Corollary~\ref{lem:poincare-wirtinger}. 

If $F1=0$, the functional is unchanged
when $u_k$ is replaced by $w_k$, so we may assume $c_k=0$. 

Otherwise, if $F1\ne0$, then
\begin{equation*}
  |c_k|\,\|F1\|_Y\le\|Fu_k-g\|_Y+\|F\|\,\|w_k\|_{L^1}+\|g\|_Y
\end{equation*}
is bounded. In both cases $(u_k)$ is bounded in $BV_\Phi(\Omega)$. By
Theorem~\ref{thm:compactL1}, a subsequence converges in $L^1(\Omega)$ to some
$u$. Then $Fu_k\to Fu$ in $Y$, and $TV_\Phi$ is lower semicontinuous in $L^1(\Omega)$, so $u$ is a minimizer.
\end{proof}

\appendix

\section{Deferred proofs}\label{app:proofs}

\begin{proof}[Proof of Theorem \ref{thm:meyersserrin}]

\emph{Step 1: annuli.} Fix $t_0\in(0,1]$, put $t_j:=2^{-j}t_0$, and let
\begin{equation*}
  \Omega_0:=\{x\in\Omega:d(x)>t_1\},\qquad
  \Omega_j:=\{x\in\Omega:t_{j+1}<d(x)<t_{j-1}\},\quad j\ge1 .
\end{equation*}
These open sets cover $\Omega$, each satisfies $\overline{\Omega_j}\subset\Omega$,
and each point lies in at most three of them. Let $\{\varphi_j\}$ be a smooth
partition of unity on $\Omega$ with $\operatorname{supp}\varphi_j\subset\Omega_j$,
and put $c_j:=c_{\overline{\Omega_j}}>0$, so that
$\Phi(y,p)\ge c_j|p|$ for $y\in\Omega_j$. Note that $c_j\to0$ is allowed.

\emph{Step 2: mollification radii.} Let $\kappa_\varepsilon$ be a standard
(even) mollifier and fix $\delta\in(0,1)$. For each $j$ choose
$\varepsilon_j\in(0,\delta]$ so small that
\begin{align}
  &\operatorname{supp}\bigl(\kappa_{\varepsilon_j}*(u\varphi_j)\bigr)
    \subset\Omega_j':=\{x:\operatorname{dist}(x,\Omega_j)<\tfrac12t_{j+2}\},
    \label{eq:ms-supp}\\
  &\|\kappa_{\varepsilon_j}*(u\varphi_j)-u\varphi_j\|_{L^1}
   +\|\kappa_{\varepsilon_j}*(u\nabla\varphi_j)-u\nabla\varphi_j\|_{L^1}
   \le2^{-j}\delta\,t_{j+1},
    \label{eq:ms-L1}\\
  &\eta_\Phi(\varepsilon_j)\le\delta\,c_j .
    \label{eq:ms-mod}
\end{align}
By \eqref{eq:ms-mod}, if $y\in\Omega_j$ and $|x-y|<\varepsilon_j$, then
$\Phi(x,p)\le\Phi(y,p)+\delta c_j|p|\le(1+\delta)\Phi(y,p)$ for all $p$. Put
\begin{equation*}
  u_\delta:=\sum_{j\ge0}\kappa_{\varepsilon_j}*(u\varphi_j).
\end{equation*}
Since $\Omega_j'\subset\{d<t_{j-1}+\tfrac12t_{j+2}\}$ and $t_j\to0$, every point
of $\Omega$ has a neighborhood meeting only finitely many $\Omega_j'$. Therefore, by \eqref{eq:ms-supp} the sum is locally finite, and $u_\delta\in C^\infty(\Omega)$. As $u=\sum_ju\varphi_j$, \eqref{eq:ms-L1} and $t_{j+1}\le1/2$ give
\begin{equation*}
    \|u_\delta-u\|_{L^1(\Omega)}\le\sum_j2^{-j}\delta\,t_{j+1}\le2\delta.
\end{equation*}
\emph{Step 3: upper bounds.} Since $\sum_j\nabla\varphi_j=0$ on $\Omega$,
\begin{equation*}
  \nabla u_\delta=\sum_j\kappa_{\varepsilon_j}*(\varphi_j\,Du)+R,
  \qquad
  R:=\sum_j\bigl[\kappa_{\varepsilon_j}*(u\nabla\varphi_j)-u\nabla\varphi_j\bigr],
\end{equation*}
with $\|R\|_{L^1(\Omega)}\le\delta$ by \eqref{eq:ms-L1}. 

Fix $j$ and $x$. Since $Du=\tau_u|Du|$, we can write
$\kappa_{\varepsilon_j}*(\varphi_jDu)(x)=\int\tau_u\,d\mu_x$, where
$d\mu_x(y):=\kappa_{\varepsilon_j}(x-y)\varphi_j(y)\,d|Du|(y)$ is a finite
positive measure. By \eqref{eq:jensen},
\begin{equation*}
  \Phi\bigl(x,\kappa_{\varepsilon_j}*(\varphi_jDu)(x)\bigr)
  \le\int\Phi\bigl(x,\tau_u(y)\bigr)\,d\mu_x(y).
\end{equation*}
The integrand vanishes unless $y\in\Omega_j$ and $|x-y|<\varepsilon_j$, and for
such $y$ the consequence of \eqref{eq:ms-mod} gives
$\Phi(x,\tau_u(y))\le(1+\delta)\Phi(y,\tau_u(y))$. Hence
\begin{equation}\label{eq:mollfinsler}
  \Phi\bigl(x,\kappa_{\varepsilon_j}*(\varphi_jDu)(x)\bigr)
  \le(1+\delta)\int\kappa_{\varepsilon_j}(x-y)\varphi_j(y)\,
    \Phi\bigl(y,\tau_u(y)\bigr)\,d|Du|(y).
\end{equation}
Write $a_j:=\kappa_{\varepsilon_j}*(\varphi_jDu)$, so that
$\nabla u_\delta=\sum_ja_j+R$. By subadditivity of $\Phi(x,\cdot)$ and $\Phi(x,R)\le\Lambda_\Phi|R|$,
\begin{equation*}
  \Phi(x,\nabla u_\delta)\le\sum_j\Phi(x,a_j)+\Lambda_\Phi|R| .
\end{equation*}
Integrating \eqref{eq:mollfinsler} in $x$ and using Tonelli's theorem with
$\int\kappa_{\varepsilon_j}(x-y)\,dx=1$ gives $\int_\Omega\Phi(x,a_j)\,dx\le(1+\delta)\int\varphi_j\,\Phi(y,\tau_u)\,d|Du|$. Summing over $j$, and using $\sum_j\varphi_j=1$, \eqref{eq:Phi-representation} and $\|R\|_{L^1}\le\delta$, we obtain
\begin{equation}\label{eq:ms-upper}
  TV_\Phi(u_\delta)=\int_\Omega\Phi(x,\nabla u_\delta)\,dx
  \le(1+\delta)\,TV_\Phi(u)+\Lambda_\Phi\delta .
\end{equation}
In particular, since $u_\delta\in C^\infty(\Omega)\cap L^1(\Omega)$ by Step~2 and the right-hand side of \eqref{eq:ms-upper} is finite, $u_\delta\in W^{1,1}_\Phi(\Omega)$. The same computation with $|\cdot|$ in place of $\Phi$, restricted to an open $U\Subset\Omega$, gives
\begin{equation}\label{eq:ms-local}
  |Du_\delta|(U)\le\sum_j\int(\kappa_{\varepsilon_j}*\mathbf 1_U)\,\varphi_j\,d|Du|
    +\delta\le|Du|(U^\delta)+\delta,
\end{equation}
where $U^\delta:=\{x:\operatorname{dist}(x,U)<\delta\}$, since
$\kappa_{\varepsilon_j}*\mathbf 1_U\le\mathbf 1_{U^\delta}$ for
$\varepsilon_j\le\delta$.

\emph{Step 4: (i) and (ii).} Let $\delta_k:=1/(k+1)$ and let $u_k:=u_{\delta_k}$ be the function constructed in Steps~2--3 with $\delta=\delta_k$. Then $u_k\to u$ in $L^1(\Omega)$, and by lower semicontinuity (Proposition~\ref{prop:lsc}) and
\eqref{eq:ms-upper}, $TV_\Phi(u_k)\to TV_\Phi(u)$. If $U\Subset\Omega$ is open, then $|Du|(U)\le\liminf_k|Du_k|(U)$ by lower semicontinuity of the total variation on $U$, while \eqref{eq:ms-local} gives $\limsup_k|Du_k|(U)\le|Du|(\overline U)$, which equals $|Du|(U)$ if $|Du|(\partial U)=0$.

\emph{Step 5: (iii).} The $j$-th term $\kappa_{\varepsilon_j}*(u\varphi_j)-u\varphi_j$ of $u_\delta-u$ is supported in $\Omega_j'$, by \eqref{eq:ms-supp} and $\operatorname{supp}\varphi_j\subset\Omega_j$. Since $\Omega_j\subset\{d>t_{j+1}\}$, $\Omega_j'$ enlarges $\Omega_j$ by $\tfrac12t_{j+2}=\tfrac14t_{j+1}$, and $d$ is $1$-Lipschitz, we have $\Omega_j'\subset\{d>\tfrac34t_{j+1}\}$.

Let $\rho<t_2$ and choose $\tilde{j}\ge2$ with $t_{\tilde{j}+1}\le\rho<t_{\tilde{j}}$. For $j\le \tilde{j}-2$, $\tfrac34t_{j+1}\ge\tfrac34t_{\tilde{j}-1}=3t_{\tilde{j}+1}>t_{\tilde{j}}>\rho$, so these terms vanish on $\Sigma_\rho$. For the remaining terms, $t_{j+1}\le t_{\tilde{j}}\le2\rho$, and \eqref{eq:ms-L1} gives
\begin{equation*}
  \|u_\delta-u\|_{L^1(\Sigma_\rho)}
  \le\sum_{j\ge \tilde{j}-1}2^{-j}\delta\,t_{j+1}
  \le2^{2-\tilde{j}}\delta\,t_{\tilde{j}}\le2^{3-\tilde{j}}\delta\,\rho .
\end{equation*}
Since $\tilde{j}\to\infty$ as $\rho\downarrow0$, it follows that
$\rho^{-1}\|u_\delta-u\|_{L^1(\Sigma_\rho)}\to0$, and Corollary~\ref{cor:zerotrace} applied to $u_\delta-u\in BV_\Phi(\Omega)$ gives $\operatorname{Tr}u_\delta=\operatorname{Tr}u$.
\end{proof}

\begin{proof}[Proof of Lemma~\ref{lem:gaussgreen}]
The bound $|\varphi\cdot\tau_u|\le C\,\Phi(x,\tau_u)$ follows from \eqref{eq:gen-CS} with $p=\pm\tau_u$, and its integrability from \eqref{eq:Phi-representation}. The boundary integral is finite by Theorem~\ref{thm:trace}(i).

\emph{Cut-off.} Fix $\theta\in C^\infty(\mathbb R)$ with $\theta=0$ on $(-\infty,1]$, $\theta=1$ on $[2,\infty)$ and $\theta'\ge0$, and for $0<2\sigma<h$ put $\theta_\sigma:=\theta(d/\sigma)$ on $\Omega$. Since $d$ is $C^1$ on $\Sigma_h$ by Lemma~\ref{lem:normal}, $\theta_\sigma\in C^1(\Omega)$ is Lipschitz, and $\theta_\sigma\varphi$ is a continuous field with support in the compact set $\{x\in\overline\Omega:d(x)\ge\sigma\}\subset\Omega$ and bounded divergence $\operatorname{div}(\theta_\sigma\varphi)=\theta_\sigma\operatorname{div}\varphi
+\varphi\cdot\nabla\theta_\sigma$. Since $u\in BV_{\rm loc}(\Omega)$ by Proposition~\ref{prop:rep}, testing the definition of $Du$ against the mollified fields, which converge uniformly with divergences converging a.e.\ and boundedly, gives
\begin{equation}\label{eq:gg-three}
  \int_\Omega\theta_\sigma u\operatorname{div}\varphi\,dx
  +\int_\Omega u\,\varphi\cdot\nabla\theta_\sigma\,dx
  =-\int_\Omega\theta_\sigma\,\varphi\cdot\tau_u\,d|Du| .
\end{equation}
As $\sigma\downarrow0$, $\theta_\sigma\to1$ pointwise on $\Omega$, so the first term tends to $\int_\Omega u\operatorname{div}\varphi\,dx$ and the right-hand side to $-\int_\Omega\varphi\cdot\tau_u\,d|Du|$, by dominated convergence with dominating functions $|u|\,\|\operatorname{div}\varphi\|_\infty$ and $C\,\Phi(x,\tau_u)$.

\emph{Boundary layer.} By Lemma~\ref{lem:normal}(ii),
$\nabla\theta_\sigma=\sigma^{-1}\theta'(d/\sigma)\nabla d=-\sigma^{-1}\theta'(d/\sigma)\,\nu\circ\pi$, which vanishes outside $\{\sigma<d<2\sigma\}$. With $w_t:=J(\cdot,t)\,u(\Psi(\cdot,t))$ as in Theorem~\ref{thm:trace}(v) and $\Theta(z,t):=\varphi(\Psi(z,t))\cdot\nu(z)$, \eqref{eq:area} gives
\begin{equation*}
  \int_\Omega u\,\varphi\cdot\nabla\theta_\sigma\,dx
  =-\int_0^{2\sigma}\frac1\sigma\,\theta'\Bigl(\frac t\sigma\Bigr)
    \int_{\partial\Omega}\Theta(z,t)\,w_t(z)\,d\mathcal H^{n-1}(z)\,dt .
\end{equation*}
Since $\sigma^{-1}\int_0^{2\sigma}\theta'(t/\sigma)\,dt=1$ and $\Theta(z,0)=\varphi(z)\cdot\nu(z)$, this differs from $-\int_{\partial\Omega}(\varphi\cdot\nu)\operatorname{Tr}u\,d\mathcal H^{n-1}$ by at most the supremum over a.e.\ $t\in(0,2\sigma)$ of
\begin{align}\nonumber
  &\int_{\partial\Omega}|\Theta(\cdot,t)-\Theta(\cdot,0)|\,|w_t|\,d\mathcal H^{n-1}
  +\int_{\partial\Omega}|\Theta(\cdot,0)|\,|w_t-\operatorname{Tr}u|\,d\mathcal H^{n-1}\\
  &\qquad\le\omega_\varphi(2\sigma)\,\|w_t\|_{L^1(\partial\Omega)}
    +\|\varphi\|_\infty\,\varepsilon_u(2\sigma), \label{eq:boundary-diff}
\end{align}
where $\omega_\varphi$ is the modulus of continuity of $\varphi$ on
$\overline\Omega$, and we used $|\Psi(z,t)-z|=t$ and Theorem~\ref{thm:trace}(v). Since $\|w_t\|_{L^1(\partial\Omega)}\le\|\operatorname{Tr}u\|_{L^1(\partial\Omega)}+\varepsilon_u(h)$ is bounded independently of $\sigma$ and $t$, while $\omega_\varphi(2\sigma)\to0$ and $\varepsilon_u(2\sigma)\to0$, the right-hand side of \eqref{eq:boundary-diff} tends to zero as $\sigma\downarrow0$. Hence
\begin{equation*}
  \int_\Omega u\,\varphi\cdot\nabla\theta_\sigma\,dx\ \longrightarrow\
  -\int_{\partial\Omega}(\varphi\cdot\nu)\operatorname{Tr}u\,d\mathcal H^{n-1},
\end{equation*}
and letting $\sigma\downarrow0$ in \eqref{eq:gg-three} gives \eqref{eq:gaussgreen}.
\end{proof}

\begin{proof}[Proof of Theorem \ref{thm:decomp}]
By Proposition~\ref{prop:decomp-upper} it remains to prove ``$\ge$''. Let
$\xi:=-\tau_u$ on $\Omega$, and $\xi:=\nu\operatorname{sgn}(\operatorname{Tr}u)$ on
$\partial\Omega$ (with $\xi:=\nu$ where $\operatorname{Tr}u=0$). By
Lemma~\ref{lem:gaussgreen}, every field $\varphi$ admissible up to the boundary
satisfies
\begin{equation}\label{eq:gg-g}
  \int_\Omega u\operatorname{div}\varphi\,dx
  =\int_\Omega\varphi\cdot \xi\,d|Du|
   +\int_{\partial\Omega}\varphi\cdot \xi\,|\operatorname{Tr}u|\,d\mathcal H^{n-1},
\end{equation}
and $\Phi(x,\xi)=\Phi(x,\tau_u)$ in $\Omega$, $\Phi(z,\xi)=\Phi(z,\nu)$ on
$\partial\Omega$, by evenness. Fix $\varepsilon\in(0,1)$.

\emph{Step 1: a thin collar.} Since $\int_\Omega\Phi(x,\tau_u)\,d|Du|<\infty$,
there is $t>0$ with $\int_{\{d\le t\}}\Phi(x,\tau_u)\,d|Du|<\varepsilon$. The set
$U:=\{d>t\}$ is open with $U\Subset\Omega$, and Step~3 of the proof of
Proposition~\ref{prop:rep} provides $\varphi_1\in C^\infty_c(U;\mathbb R^n)$,
admissible, with
\begin{equation*}
  \int_\Omega\varphi_1\cdot \xi\,d|Du|\ge\int_U\Phi(x,\tau_u)\,d|Du|-\varepsilon
  \ge TV_\Phi(u)-2\varepsilon .
\end{equation*}

\emph{Step 2: a continuous boundary field.} The measure $\beta$ on $\partial\Omega$ given by $\beta(E):=\int_E|\operatorname{Tr}u|\,d\mathcal H^{n-1}$ is finite.
By Lusin's theorem there is a compact $K\subset\partial\Omega$ with
$\beta(\partial\Omega\setminus K)\le\varepsilon$ and $\xi|_K$ uniformly continuous.

Choose $r\in(0,t/3)$ with $\omega_A(r)\le\varepsilon$, where $\omega_A$ is the modulus of continuity of $A$ on $\overline\Omega$ in operator norm, and $|\xi(z)-\xi(y)|\le\varepsilon$ for $z,y\in K$ with $|z-y|<r$. Cover $K$ by finitely many balls $B_r(y_k)$, $y_k\in K$, and let $\chi_k\in C^\infty_c(B_r(y_k))$ be nonnegative with $\sum_k\chi_k\le1$ and $\sum_k\chi_k=1$ on $K$. By Remark~\ref{rem:fact}, choose $f_k\in\overline B_{Z^*}$ with $f_k(A(y_k)\xi(y_k))=\Phi(y_k,\xi(y_k))$, and put
\begin{equation*}
  \psi(x):=A(x)^*\sum_k\chi_k(x)f_k,\qquad x\in\overline\Omega .
\end{equation*}
This field is continuous on $\overline\Omega$ with bounded divergence $\sum_k\bigl(\chi_k\operatorname{div}(A^*f_k)+\nabla\chi_k\cdot A^*f_k\bigr)$, and it vanishes outside the $r$-neighborhood of $\partial\Omega$. Since $\sum_k\chi_kf_k\in\overline B_{Z^*}$, \eqref{eq:fact-ball} gives $\psi(x)\in B^\circ_\Phi(x)$, so $\psi$ is admissible up to the boundary.

For $z\in K$ with $\chi_k(z)>0$ we have $|z-y_k|<r$. Put $\delta_k:=\|A(z)\xi(z)-A(y_k)\xi(y_k)\|_Z$. Using $|\xi|=1$, $\|A(y_k)\|\le\Lambda_\Phi$ and $|\xi(z)-\xi(y_k)|\le\varepsilon$,
\begin{equation*}
  \delta_k\le\|A(z)-A(y_k)\|+\|A(y_k)\|\,|\xi(z)-\xi(y_k)|\le(1+\Lambda_\Phi)\varepsilon .
\end{equation*}
Since $\Phi(y_k,\xi(y_k))=\|A(y_k)\xi(y_k)\|_Z\ge\Phi(z,\xi(z))-\delta_k$,
\begin{equation*}
  \bigl(A(z)^*f_k\bigr)\cdot \xi(z)=f_k\bigl(A(z)\xi(z)\bigr)
  \ge\Phi(y_k,\xi(y_k))-\delta_k
  \ge\Phi(z,\xi(z))-2(1+\Lambda_\Phi)\varepsilon .
\end{equation*}
Averaging with the weights $\chi_k(z)$, which sum to $1$ on $K$, and using
$|\psi\cdot \xi|\le\Phi(z,\xi)\le\Lambda_\Phi$ on $\partial\Omega\setminus K$ by \eqref{eq:gen-CS},
\begin{equation*}
  \int_{\partial\Omega}\psi\cdot \xi\,d\beta
  \ge\int_{\partial\Omega}\Phi(z,\nu)\,d\beta
   -2(1+\Lambda_\Phi)\varepsilon\,\beta(\partial\Omega)-2\Lambda_\Phi\varepsilon .
\end{equation*}

\emph{Step 3: gluing.} Put $\varphi:=\varphi_1+\psi$. The two terms have disjoint supports, since $\varphi_1$ vanishes outside $\{d>t\}$ and $\psi$ outside the $r$-neighborhood of $\partial\Omega$, with $r<t/3$. Hence $\varphi$ is admissible up to the boundary. In \eqref{eq:gg-g}, the contribution of $\psi$ in $\Omega$ satisfies
\begin{equation*}
  \Bigl|\int_\Omega\psi\cdot \xi\,d|Du|\Bigr|
  \le\int_{\{d\le t\}}\Phi(x,\tau_u)\,d|Du|<\varepsilon ,
\end{equation*}
since $|\psi\cdot \xi|\le\Phi(x,\tau_u)$ by \eqref{eq:gen-CS}, while $\varphi_1$ vanishes on $\partial\Omega$. Combining with Steps~1 and~2,
\begin{equation*}
  \overline{TV}_\Phi(u)\ge\int_\Omega u\operatorname{div}\varphi\,dx
  \ge TV_\Phi(u)+\int_{\partial\Omega}\Phi(z,\nu)\,|\operatorname{Tr}u|\,
    d\mathcal H^{n-1}-C\varepsilon ,
\end{equation*}
with $C$ depending only on $\Lambda_\Phi$ and $\beta(\partial\Omega)$. Since
$\varepsilon$ was arbitrary, this proves ``$\ge$''.
\end{proof}
 
\printbibliography
 
\end{document}